\documentclass{amsart}
\usepackage{amscd}
\numberwithin{equation}{section}
\usepackage{algorithm}
\usepackage{algpseudocode}
\usepackage{amsmath}
\usepackage{latexsym}
\usepackage{graphicx}
\usepackage{subfigure}
\usepackage{color}
\usepackage{psfrag}
\usepackage{amssymb,amsfonts,amstext,graphicx}
\usepackage[curve]{xypic}
\usepackage[all]{xy}
\usepackage{longtable}
\usepackage{booktabs}
\usepackage{amsmath}
\usepackage{amssymb}
\usepackage{cancel}
\usepackage{xcolor}

\def\Lie{\mathop{\text{Lie}}}

\def\gkdim{\operatorname {GK dim}}
\def\gldim{\operatorname {gl\,dim}}
\def\deg{\operatorname {deg}}

\newcommand{\Span}{\mathop{\mathrm{Span}}}

\newtheorem{lemma}{Lemma}[section]
\newtheorem{proposition}[lemma]{Proposition}
\newtheorem{theorem}[lemma]{Theorem}

\newtheorem{corollary}[lemma]{Corollary}

\theoremstyle{definition}

\newtheorem{definition}[lemma]{Definition}

\newtheorem{defconvention}[lemma]{Definition-Convention}
\newtheorem{defnotation}[lemma]{Definition-Notation}

\newtheorem{openquestion}[lemma]{Open Question}

{

}

\theoremstyle{remark}

\newtheorem{remark}[lemma]{Remark}

\newcommand{\asX}{\langle X \rangle}

\newdimen\uboxsep \uboxsep=1ex
\def\uboxn#1{\vtop to 0pt{\hrule height 0pt depth 0pt\vskip\uboxsep
\hbox to 0pt{\hss #1\hss}\vss}}

\def\uboxs#1{\vbox to 0pt{\vss\hbox to 0pt{\hss #1\hss}
\vskip\uboxsep\hrule height 0pt depth 0pt}}

\title
[Algebras defined by Lyndon words ] {Algebras defined by Lyndon words and Artin-Schelter regularity II}


\thanks{}

	\author{Tatiana Gateva-Ivanova}
	\address{
		American University in Bulgaria\\
		2700, Blagoevgrad\\
		Bulgaria\\
		and\\
		IMI BAS
	}

	\email{tatyana@aubg.edu}
	\author{Violeta N. Ivanova-Rohling}
	\address{Department of Physics, University of Konstanz,
		78457 Konstanz, Germany}
	\address{Institute of Mathematics and Informatics,
		Bulgarian Academy of Sciences, 1113 Sofia, Bulgaria}
	\email{violeta.ivanova@uni-konstanz.de}
	\email{violeta@math.bas.bg}
\thanks{The second author was funded during the main part of this work by the
	Deutsche Forschungsgemeinschaft (DFG, German Research Foundation) -- Project
	No.~527263720.}
	
\begin{document}
\date{\today}
\begin{abstract}
Let $X$ be an alphabet of order 2, or 3, $X= \{x<y \}$ or $X = \{x< y <z\}$, and let $K$ be a field of characteristic $0$. We use Lyndon pairs $(N,W)$ in the alphabet  $X$, 
to classify the 8 dimensional \emph{standard monomial Lie algebras} $\mathfrak{g}=Lie(X)/([W])$ over $K$ generated by $X$ and with defining relations 
the set $[W]$ of all standard bracketings $[w], w \in W$. In this case $[W]$ forms a Gr\"{o}bner-Shirshov basis of the Lie ideal $J= ([W])$ of the free Lie $K$-algebra $Lie(X)$. As a result we classify Artin-Schelter regular algebras 
of global dimension $8$ in two and three generators
occurring as enveloping $U = U\mathfrak{g}$ of \emph{standard monomial Lie algebras}. 
We find an interesting combinatorial condition in terms of $N$ and $W$ necessary and sufficient so that the set
$[W]$ forms a Gr\"{o}bner-Shirshov basis. 
\end{abstract}

\maketitle

\setcounter{tocdepth}{1}
\tableofcontents

\section{Preliminaries}
\label{sec:preliminaries}
In this section we recall basic notions and facts used in the paper. Our main reference is \cite{GI22},
a reader who is familiar with \cite{GI22} may skip the preliminaries and proceed with the next section.

Let $X= \{x_1, x_2, \cdots,  x_n\}$  be a finite alphabet.
We denote by $X^*$ the free monoid generated by $X$, and by
 $X^{+}$ -the free semigroup generated by $X$,
$X^{+}= X^* \setminus \{1\}$, (the empty word is
denoted by $1$). Throughout the paper $K$ will denote a field of characteristic zero,  $K\asX$ -the
free associative $K$-algebra generated by $X$ and $Lie(X)$-the free Lie $K$- algebra generated by $X$.
As usual, the length of a word $w\in X^{+}$ is denoted by $|w|$. We
shall consider the canonical grading by length on $K \asX$, assuming
each $x \in X$ has degree $1$.

In the paper we shall use three distinct orderings on $X^{+}$ (denoted by
distinct notation) which will be introduced gradually and used in
different contexts.

The  first order is the so called  "divisibility order", "$\sqsubset$".
This is a partial ordering on the set $X^{+}$ defined as:
$a\sqsubset b$ \emph{iff} $a$ is a proper subword (segment) of $b$,
i.e. $b = uav$, $|b|> |a|$, $u = 1$, or $v = 1$ is possible. In
the case when $b = av, a, v  \in X^{+} $,   $a$ is called \emph{a
proper left factor (segment) of} $b$. Proper right factors (segments) are
defined analogously.

Let $V$ be a set of monomials in $X^{+}$, $V \neq \emptyset$. A
monomial $w \in V$ is \emph{a minimal element of $V$ with respect to the ordering
"$\sqsubseteq$}" if it does not contain as a proper subword any
monomial  $u \in V$. Clearly, for any $u \in V$ there exists a unique
minimal element $w \in V$, with $w \sqsubseteq u.$

A nonempty subset $W\subseteq X^{+}$ is called \emph{an antichain of
monomials} (or shortly \emph{an antichain}) if any two elements $u,
v\in W, u \neq v$ are not comparable with respect to ``$\sqsubset$".
In other words, $W$ is an antichain of monomials if every monomial
$a \in W$ is minimal with respect to  ``$\sqsubset$".

Let $V$ be  a nonempty set of monomials in   $X^{+}$.
Then the set
\[
\label{eqW_S} W=W_V= \{u \in V \mid u\; \text{is minimal in} \; V\;
\text{with respect to}\; \sqsubset\} \]  is  the unique maximal
antichain of monomials in $V$ such that every $u \in
V$ has a subword $w \in W$.

Let $V$, and $W$ be as above. A monomial $a\in X^{\ast}$ is
$V$-\emph{normal} ($V$-\emph{standard}) if $a$ does not contain as a
subword any $u \in V$. Clearly $a$ is $V$-normal \emph{iff} $a$ is
$W$-normal. Denote by $\mathfrak{N}(W)$  the set of $W$-normal words
\[\mathfrak{N}(W) = \{a \in X^{\ast}\mid a \; \text{is $W$-normal}\}.\]
\emph{The set} $\mathfrak{N}(W)$ \emph{is closed under taking subwords}.
Such a set  is called \emph{an order ideal of monomials}, or  \emph{o.i.m.},
\cite{Anick86}.

Conversely, each   nonempty order ideal of monomials $\mathfrak{N}
\subset X^{+}$ determines uniquely an antichain of monomials $W=
W(\mathfrak{N})$, so that $\mathfrak{N}= \mathfrak{N}(W)$. Indeed,
the complement $V = X^{\ast} \setminus \mathfrak{N} $ has a unique maximal
antichain of monomials $W= W_V$, and the following implications are
in force.
\[\begin{array}{c}
a \in \mathfrak{N} \Longleftrightarrow \; a \;\text{is $W$- normal};\quad
v \in V \Longleftrightarrow w \sqsubseteq v, \quad\text{for
some}\quad w \in W. \end{array}\]
In this case   $W$ is called
\emph{the set of obstructions for} $\mathfrak{N}$, \cite{Anick86}.
Note that $W$ satisfies the following condition
\[
 W  = \{w \in X^{\ast}\mid w \; \text{is not in }\;
\mathfrak{N}\;\text{but any proper subword $u$ of $w$ is in}\;
\mathfrak{N} \}.
\]

The natural duality between $\mathfrak{N}$ and $W=W(\mathfrak{N})$ is discussed with more details in Section 3, \cite{GI22}.
We recall briefly some facts from (noncommutative)
Gr\"{o}bner bases theory.
By convention in all cases when
Gr\"{o}bner basis of an  ideal $I$ in $K \asX$ is considered we
shall use the degree-lexicographic ordering $\prec$ on $X^{\ast}$
extending the (inverse) ordering
\begin{equation}
\label{Ordeq1}
x_1 \succ  x_2 \succ\cdots
\succ   x_{n-1}\succ x_{n}
\end{equation}
 on $X$.

Suppose $f \in K\asX$ is a nonzero polynomial, then its highest
monomial with respect to $\prec$ will be denoted by $\overline{f}$. One has
$f = \alpha\overline{f} + \sum_{1 \leq i\leq m} \alpha_i u_i$, where
$\alpha, \alpha_i \in K$, $\alpha \neq 0,$ $u_i\in X^{\ast}, u_i
\prec \overline{f}$. Given a set $F \subseteq K \asX$ of
noncommutative polynomials,
 $\overline{F}$ denotes the set
 \[\overline{F} = \{\overline{f}\mid f \in F, f \neq 0\}.\]

The free associative algebra $\mathfrak{A}=K \asX$ is naturally graded by length,
\[\mathfrak{A} = \bigoplus_{m\ge 0}\mathfrak{A}_m, \; \text{where}\;   \mathfrak{A}_0= K,\;
\mathfrak{A}_m = \Span \{u \in X^m, m \geq 1\}.\]
Let  $I$ be a two sided graded ideal in $K \asX$
\emph{generated by homogeneous polynomials of degree $\geq 2$ },
so $I = \bigoplus_{m\ge 2}I_m$, with $I_m = I\bigcap \mathfrak{A}_m$. Then the quotient
algebra $A = K \asX/ I$ is finitely generated and inherits its
grading $A=\bigoplus_{m\ge 0}A_m$ from $\mathfrak{A}= K \asX$. We shall work with
the so called \emph{normal} $K$-basis of $A$.

A monomial $u \in X^{\ast}$ is said to be \emph{normal mod I }
\emph{iff}  it is $\overline{I}$-normal. The set
$\mathfrak{N}(I)$ of normal modulo $I$ monomials coincides with
$\mathfrak{N}(\overline{I})$.

Let $W=W(\overline{I})$ be the
 maximal antichain of monomials in $\overline{I}$, then $u$ is normal (mod I)
\emph{iff} $u$ is $W$-normal.
Hence  $W$ is the obstruction set for
$\mathfrak{N}(I)$ and there are equalities of sets
\begin{equation}
\label{N1eq1}
\mathfrak{N}(I) = \mathfrak{N}(W) = \{u \in X^{\ast}\mid u \;
\text{is normal mod} \; I \}.
\end{equation}

In particular, the free
monoid $X^{\ast}$ splits as a disjoint union
\begin{equation}
\label{X1eq2}
X^{\ast}=  \mathfrak{N}(I)\bigsqcup \overline{I} =\mathfrak{N}(W)\bigsqcup \overline{I}.
\end{equation}
The free associative algebra $\mathfrak{A} = K \asX $ splits into a direct sum of $K$-subspaces
  $K \asX \simeq  \Span_{K} \mathfrak{N}\bigoplus I$,
and there are isomorphisms of vector spaces
\begin{equation}
\label{A-Neq4}
\begin{array}{c}
A \simeq \Span_{K} \mathfrak{N},\\
\\
A_m \simeq \Span_{K} \mathfrak{N}^{(m)}, \; \dim A_m =
|\mathfrak{N}^{(m)}|, \; m= 0, 1, 2, 3, \cdots ,
\end{array}
\end{equation}
where  $\mathfrak{N}^{(m)}$ is \emph{the set of all normal words of length}
$m$.

\begin{definition}
\label{obstructions2def}
Given $A = K \asX/ I$, $\mathfrak{N} = \mathfrak{N}(I),$  and $W= W(I)$ as above we shall
also
refer to
 $W$ as \emph{the set of obstructions for $A$},  \cite{GIF}.  The algebra $A_W := K \asX/ (W)$ is called  \emph{the monomial algebra associated to} $A$.
\end{definition}

\begin{definition}
\label{s.f.p.def}
A subset
$G \subseteq I$
of monic polynomials is \emph{a Gr\"{o}bner
basis of $I$ (with respect to $\prec$)} if (i) $G$ generates $I$ as a
two-sided ideal, and (ii) there is an equality of sets of normal words $\mathfrak{N}(\overline{G}) =
\mathfrak{N}(I)$.

A Gr\"{o}bner basis $G$ of
$I$ is \emph{reduced} if each  $f \in G$ is reduced modulo
$G \setminus \{f\}$, that is $f$ is a linear combination of normal modulo 
$G- \{f\}$ monomials.
It is known  that each ideal $I$ of $K\asX$ has a uniquely determined  reduced
Gr\"{o}bner basis $G= G(I)$ (with respect to $\prec$). However, $G$ may be infinite.

The set of obstructions $W= W(I)$ coincides with the set of highest monomials $\overline{G(I)}$ of the reduced
Gr\"{o}bner basis $G= G(I)$
\[
W(I)= \overline{G(I)}.
\]
In particular, the reduced Gr\"{o}bner basis $G(I)$
is finite if and only if the  set of obstructions $W$ is finite. In
this case the algebra $A = K\langle X\rangle / (G)$ is
called \emph{a standard finitely presented algebra}, or shortly
\emph{an s.f.p. algebra}.
\end{definition}
In \cite{GIF} the first author initiated the study of
algebraic and homological properties \emph{of graded associative
algebras for which the set of obstructions consists of Lyndon
words}. Lyndon words and Lyndon-Shirshov bases are widely used in
the context of Lie algebras and their enveloping algebras. 

\subsection{Lyndon words and Lyndon atoms}
\label{MonLynSubsecLyn}
Consider
the \emph{pure} \emph{lexicographic ordering} "$ < $" on the set $X^{+}$
which extends the ordering $x_1 < x_2 < \cdots < x_n$ on $X$ as
follows: for any $u,v \in X^{+}\;$ $u < v$ \emph{iff } either $u$ is
a proper left factor of $v$ ($v = ub, b \in X^{+}$), or
$u = axb, v = ayc$, where  $x<y; \; x,y \in X,\; a,b,c \in X^*$.

So  $<$ is a linear ordering on the set $X^{+}$ compatible with the
left multiplication in $X^{+}$.

The following simple relation between the two (fixed) orderings $\prec$ and $<$ on the free semigroup $X^{+}$
is in force:
\begin{equation}
 \label{orderdef}
u \prec v  \; \text{\emph{iff}}\;   |u| < |v|,\;
                                        \text{or}\;
                                        |u| = |v|\; \text{and}\; u >
                                        v.
\end{equation}
For example, if $X= \{x < y\}$, one has $xxy < xyy$, but $xxy \succ xyy$.

\begin{defnotation}
\label{Lyndonworddef} \cite{Lo}
A nonperiodic word $u \in
X^{+}$ is \emph{a Lyndon word} if it is minimal, with respect to
$<$, in its conjugacy class. In other words, $u = ab, a,b\in X^{+}$
implies $u < ba$. The set of Lyndon words in $X^{+}$ will be denoted
by $L$, $L_s$ denotes the set of all Lyndon words of length $s, s = 1, 2, 3, \cdots$.
\end{defnotation}
We shall use notation, terminology and some results from \cite{GIF} and \cite{GI22}.
\begin{defnotation}
\label{Lyndonatomsdef} \cite{GIF}
Given an antichain $W$ of Lyndon words, the set of all $W$-\emph{normal
Lyndon words} is denoted by $N= N(W)$, we shall refer to it as \emph{the set of Lyndon atoms corresponding to} $W$. By definition the set of Lyndon atoms $N$
satisfies
\begin{equation}
 \label{liealgeq01}
N =N(W) = L  \bigcap \mathfrak{N}(W), \; \text{where $L$ is the set of Lyndon words} .
\end{equation}
Assume that $A = K \asX/ I$ is a graded $K$-algebra such that its set of
obstructions  $W$ consists of Lyndon monomials, then we shall also refer to the normal Lyndon words
 $N = N(W)$ as \emph{the set of Lyndon atoms for} $A$.
\end{defnotation}

\begin{definition}\cite{GI22}
\label{Lyndon_pair_def}
Let $W$ be an antichain of Lyndon words, and  $N =N(W)\subset L$ be the corresponding set of Lyndon atoms. Then the pair of sets $(N,W)$
is called \emph{a Lyndon pair}.
\end{definition}

\subsection{The canonical duality between the notions "antichains $W$ of Lyndon words" and "Lyndon atoms, $N=N(W)$", Subsection 3.3 \cite{GI22}, \cite{GIF}}
\label{sec:canonical-duality}
\begin{enumerate}
\item
Suppose that  $W \subset X^{+}$ is an antichain of Lyndon monomials and $\mathfrak{N}=\mathfrak{N}(W)$ is the set of $W$-normal monomials. By convention we shall always assume that $X\cap W= \emptyset$.
Then $W$ determines
uniquely a set of Lyndon atoms $N=N(W):= \mathfrak{N}(W) \bigcap L$. It satisfies
\[\begin{array}{ll}
\text{\textbf{C1.}}& X \subseteq N.\\
\text{\textbf{C2.}}&\forall v \in L , \forall u \in N,   v
\sqsubseteq u \Longrightarrow v \in N.\\
\text{\textbf{C3.}}& u \in N \; \Longleftrightarrow \; u \in L \;
\;\text{and}\;\; u \notin (W).
\end{array}
\]
\item
Conversely, each set $N$ of Lyndon words satisfying conditions
\textbf{C1} and \textbf{C2} determines uniquely an antichain of
Lyndon monomials $W= W(N)$, such that condition \textbf{C3} holds,
and $N$ is the set of Lyndon atoms corresponding to $W$.
In fact $W$ is the unique maximal antichain of the complement $L \setminus N.$
Moreover, if $N$ is finite of order $d$ then the corresponding antichain $W = W(N)$ is also finite
with $|W| \leq d(d-1)/2$.
\end{enumerate}
 \begin{definition} \cite{Lo}
\label{rem_rightbracket}
 Let $l \in L$ be a Lyndon word of length $\geq 2$. Then it can be factorized in a unique way as $l = uv$, where both $u$ and $v$ are Lyndon words and $v$ is of maximal length, the right standard factorization of $l$ is denoted by 
 $l = (u, v)_r$.
 \emph{The (right) standard bracketing} $[l]= [l]_{r}$ on the set $L$ of all Lyndon words is defined  inductively as follows.
 \[[x]= x, \forall x \in X,\quad  [l]_{r}:= [[u]_{r}, [v]_{r}],\;\text{where}\; l \in L\setminus X, \; l = (u,v)_{r}.\]
 The left standard bracketing $[w]_{l}$ is defined analogously, but using the left standard factorization.
\end{definition}

\begin{defconvention}
\label{defLiemonomial}
The notation $[a]$ stands for the right standard bracketing.
The Lie element $[u]$ is called also \emph{a Lyndon-Lie monomial} (\emph{corresponding to} $u$).
Given a nonempty set $W$ of Lyndon words, $W \subseteq L$, we denote by $[W]$ the set of standard bracketings of all elements of $W$:
\[
[W] = \{[w]\mid w \in
W\},
\]
and refer to it as  \emph{"the bracketing of $W$"}.
\end{defconvention}

We shall recall some important facts used in the paper. 
\begin{enumerate}
\item
For each Lyndon word $u$, the standard bracketing
$[u]$ considered as an element of the free associative algebra $\mathfrak{U}= K\asX$ is a (noncommutative) polynomial
which is a linear combination
\begin{equation}
\label{Lmeq01}
[u]= u+\sum c_a a,
\end{equation}
 where
each nonzero coefficient $c_a$ is an integer,
all (distinct) monomials $a\in X^{+}$ in this presentation satisfy $a \prec u, |a|= |u|$, in particular $\overline{[u]}= u$, see \cite{Lo}, Lemma 5.3.2, or \cite{Re}, Theorem 5.1.
\item
Considered as "commutative terms" all monomials occurring in the right-hand side of (\ref{Lmeq01}) are equal, that is the monomials $a$ and $u$
have \emph{the same multidegree}  (see Definition-Notation \ref{multidegreedef}).
\item
 The elements
\[[L]= \{[u]\mid u\in L\}\]
form a basis of $\mathfrak{L}=\Lie (X),$ the free Lie $K$-algebra generated by $X$,  see \cite{Lo}, Theorem 5.3.1, or \cite{Re}, Theorem 4.9.

In particular, for each $m \geq 1$ the set $[L_{m}]$ of \emph{Lyndon Lie monomials} of degree $m$,
\[[L_{m}]= \{[u]\mid u \in L_{m}\}\]  is a $K$-basis of the graded component
$\mathfrak{L}_{m}$ (considered as a vector space).
\end{enumerate}

\begin{defnotation}
\label{multidegreedef}
A monomial $w \in X^{\ast}$, has (\emph{a non-negative}) \emph{multidegree} $\alpha =(\alpha_1, \cdots, \alpha_n) \in \mathbb{Z}^n$, $\alpha_i \geq 0$, if $w$, considered as a
commutative term,
can be written as $w = x_1^{\alpha _1}x_2^{\alpha _2}\cdots x_n^{\alpha _n}$. In this case we write $\deg (w) =\alpha$.
In particular, the unit $1\in X^{\ast}$ has multidegree $\textbf{0} =(0, \cdots, 0)$, and $\deg(x_1) = (1,0,\cdots, 0), \; \deg(x_2)
= (0, 1, \cdots, 0), \cdots, \deg(x_n)= (0,0,\cdots, 1).$
 For each $\alpha= (\alpha _1, \alpha _2,\cdots, \alpha _n) \in \mathbb{Z}^n$, $\alpha _i \geq 0$,
 denote by $X_{\alpha}$ the set
 $X_{\alpha} = \{w \in \asX \mid \deg(w)= \alpha \}$.
  Then the free monoid $X^{\ast}$ is naturally $\mathbb{Z}^n$-graded:
\[X^{\ast} = \bigsqcup_{\alpha\in \mathbb{Z}^n, \alpha \geq \textbf{0}}  X_{\alpha}, \quad
X_{\textbf{0}} = \{1\}, \; X_{\alpha}.X_{\beta}\subseteq X_{\alpha+\beta}.\]
The set of Lyndon words $L$ inherits this grading canonically, it splits as a disjoint union
\[L= \bigsqcup_{\alpha \in \mathbb{Z}^{n}, \alpha >\textbf{0}} L_{\alpha}, \;\text{where}\; L_{\alpha} = L \bigcap X_{\alpha}.\]
The free associative algebra
generated by $X$ is also canonically $\mathbb{Z}^{n}$ -graded:
\[\mathfrak{A}= K \asX = \bigoplus_{\alpha \in \mathbb{Z}^{n}} \mathfrak{A}_{\alpha}, \;\text{where}\; \mathfrak{A}_{\alpha}= \Span  X_{\alpha}, \;   \alpha \in \mathbb{Z}^{n}.\]
\end{defnotation}


Recall that a graded Lie algebra is a Lie algebra endowed with a gradation compatible with the Lie bracket.
The free Lie algebra is naturally  $\mathbb{Z}^n$-graded:
\[\mathfrak{L}=\Lie (X) = \bigoplus_{\alpha \in \mathbb{Z}^{n}} \mathfrak{L}_{\alpha},\;\;   \mathfrak{L}_{\alpha} = \Span \{[u]\mid u \in L_{\alpha}\}, \alpha
=(\alpha_1, \cdots, \alpha_n) \in \mathbb{Z}^n, \;  \alpha_i \geq 0. \]
If $w \in L$ has multidegree $\deg (w) = \alpha$, then the standard (right) bracketing $[w]$, considered as an associative polynomial
in $\mathfrak{A}$ is a linear combination of words $u \in X_{\alpha}, u\preceq w,$ so $[w]\in \mathfrak{L}_{\alpha},$
and its highest monomial w.r.t. $\prec$ is precisely
$\overline{[w]}= w$.
Sometimes we shall also write
\[L (w): = L_{\alpha}, \;\; L (\preceq w) := \{u \in L (w), u \preceq  w\},\;\; L (\prec w) := \{u \in L (w), u \prec w\}.\]
For example, $w = xxxyyy \in L_{(3,3)}, \; L (\prec w) = \{ xxyxyy\succ xxyyxy\}$.
Let $W$ be an antichain of Lyndon monomials in $X^{+}$.
Then the  Lie ideal $J=([W])_{Lie}$ is multigraded, $J = \bigoplus_{\alpha} J_{\alpha},$ where $J_{\alpha} = J \bigcap \mathfrak{L}_{\alpha},  \alpha
\in\mathbb{Z}^n, \alpha \geq \textbf{0}$.

By $\mathfrak{C}(X, W)$ we denote the class of all associative $K$-algebras generated by the alphabet $X$ and with a set of obstructions $W$.

\subsection{If the class $\mathfrak{C}(X, W)$ contains the enveloping algebra $U$ of a graded Lie algebra then the set $N= N(W)$ is connected}

\begin{remark}
\label{remarkEqualityof Classes}
 Proposition 3.14 \cite{GI22} implies that
  each class of associative graded algebras $\mathfrak{C}(X, W)$, with obstruction set $W$ consisting of Lyndon words is also uniquely determined
  by the set of Lyndon atoms $N=N(W)$.
  Conversely, each set $N$ of Lyndon words closed under taking Lyndon subwords, and with $X \subseteq N$,
  determines uniquely a class $\mathfrak{C}(X, W)$, where $W=W(N)$, and $(N,W)$ is a Lyndon pair. By \cite[Corollary 1.8]{GI22}, see also \cite[Theorem B]{GIF}, given a class $\mathfrak{C}(X, W)$ such that the monomial algebra $A_W= K\asX/(W)$ has polynomial growth and global dimension
 $\gldim A_W = d$,  where $d\geq 1$ is fixed, then every algebra $A\in \mathfrak{C}(X, W)$ is standard finitely presented
 and has Gelfand-Kirillov dimension  $\gkdim A = d = \gldim A$.
  It is interesting to classify  all Lyndon pairs $(N, W)$ such that
  the monomial algebra $A_W= K\asX/(W)$ has polynomial growth and
 $\gldim A_W = d$,  where $d\geq 1$ is fixed.
  Our method consists of two steps:
  \begin{enumerate}
  \item Classify the sets of Lyndon atoms $N$ of a fixed finite order  $|N|= d$, $N$ must satisfy \textbf{C1, C2}.
  \item  Write down the corresponding set of obstructions $W= W(N)$, so that $(N, W)$ is a Lyndon pair.
   \end{enumerate}
  \end{remark}

\begin{definition} \cite{GI22}
\label{connect_def}
Suppose $N$ is a set of Lyndon words (possibly infinite) with conditions \textbf{C1} and \textbf{C2}.
We say that $N$ is \emph{connected} if
\begin{equation}
\label{connectedeq}
[N\bigcap L_m \neq \emptyset,\; m \geq 2] \quad\text{implies} \quad[N\bigcap L_s \neq \emptyset, \;\forall s, 1\leq s \leq m].
\end{equation}
In particular, if $N=  \{l_1<
l_2 < l_3\cdots < l_d \}$ is a finite set,
then $N$ is \emph{connected} \emph{iff} (\ref{connectedeq}) is in force
for  $m = \max \{|l_i| \mid 1 \leq i \leq d \}$, and all $s, 1 \leq s \leq m$.
\end{definition}

Suppose  $(N,W)$ is a Lyndon pair, with $|N|=d$, such that the class
 $\mathfrak{C}(X, W)$
contains the enveloping algebra $U=U\mathfrak{g}$ of a graded Lie algebra $\mathfrak{g}$. Then 
Proposition 5.11 in \cite{GI22} implies:
\begin{enumerate}
\item
\label{VIPproposition3}
 The set $N$ of Lyndon atoms is connected, and $[N]$ is a
 $K$-basis for $\mathfrak{g}.$
\item If $m = \max \{|u|\mid u \in N\}$. 
Then the Lie algebra $\mathfrak{g}$
 is nilpotent of nilpotency class $m \leq d -|X|+1.$
 \end{enumerate}


\begin{definition}\cite{GI22}
 \label{GS-basis_def}
Let $W$ be an antichain of Lyndon words.  The set of Lie monomials $[W]$ is \emph{a Gr\"{o}bner-Shirshov basis of the Lie ideal $J=([W])_{Lie}$}
if every nonzero Lie element $f \in J$, can be written as
\[
f = c[u]+\sum_{v\prec u} c_v[v]\in \Span [L],
\]
where $u = \overline{f}, c \in K^{\times}$, and
  $u=awb$, for some $w \in W, a, b \in X^{*}$.
Note that in this case $[W]$ is \emph{the reduced Gr\"{o}bner-Shirshov basis} of $J$, and $[W]_{ass}$ is \emph{the reduced Gr\"{o}bner basis} of the associative ideal $I =
(J_{ass})$ in $K\asX$.
  \end{definition}

We recall an effective method which determines if $[W]$ is a Gr\"{o}bner-Shirshov basis, see for more details \cite{GI22}.
\begin{definition}
 \label{def_composition}
Let $W$ be an antichain
of Lyndon words, $W \subset L \setminus X$.
\begin{enumerate}
\item \cite{Anick85, Anick86}  \emph{A 2-prechain} is a word $\omega = hbt$, where $h, b, t \in X^{+}$,
 and $u= hb\in W, \;v = bt\in W$. A 2-prechain $\omega$ is a \emph{2-chain} if no proper left segment of
 $\omega$ is a 2-prechain.
 Note that  every 2-prechain $\omega $ is a Lyndon
word, see for example \cite{GIF}, Proposition 6.4.

\item Suppose $\omega = hbt$ is \emph{ a 2-chain},
 where $u= hb\in W, \;v = bt\in W$, and $h, b, t \in X^{+}$.
The difference of Lie elements
\[(u,v)_{\omega}= ([u]t)-(h[v])=([u]t)-[\omega] \]
is called \emph{a Lie composition of overlap}, or also \emph{a Lie composition of intersection} (in the sense of Shirshov).
\item Suppose $u,\omega\in L$, with $\omega =aub$.
\emph{The composition of inclusion} (in the sense of Shirshov), corresponding to the pair $u,\omega$, is defined as
\[(\omega,u)_{\omega}:= [\omega]- (a[u]b). \]

Note that by assumption $W$ is \emph{an antichain} of Lyndon words, that is no $u\in W$ is a proper sub-word of some $v\in W$.
Thus compositions of inclusion, in the sense of Shirshov, will not occur in the initial step of the procedure for finding a Gr\"{o}bner-Shirshov basis
of the Lie ideal $([W])_{Lie}$. However, in the process of resolving a composition of overlap, compositions of inclusion may also occur.
\end{enumerate}
\end{definition}

The following can be extracted from \cite{GI22}.
\begin{remark}
\label{remark}
In notation as above. Let $J=([W])_{Lie}$ be the Lie ideal of $Lie(X)$ generated by [W]. The following conditions hold.
\begin{enumerate}
\item
The Lie element $(u,v)_{\omega}= ([u]t)-[\omega]$ is in the ideal $J$.
\item
One has $\overline{([u]t)} = \omega =\overline{([\omega])}$, hence, either $(u,v)_{\omega} =0,$ or
 \[0 \neq (u,v)_{\omega},\; \text{and}\; \overline{(u,v)_{\omega}}\prec\omega.\]
\item
Suppose a two-chain $\omega \in L_{\alpha}$.
Then
$(u,v)_{\omega}= ([u]t)-[\omega]$ is a homogeneous Lie element of multidegree $\alpha$, or $(u,v)_{\omega}=0$.
More precisely, $(u,v)_{\omega} \in \Span [L_{\alpha}(\prec \omega)]$.
\end{enumerate}
\end{remark}

\begin{definition}
\label{solvabledef}
Suppose $\omega$ is a 2-chain of multidegree $\alpha$, so $\omega\in L_{\alpha}$. The composition of overlap $(u,v)_{\omega}$ is \emph{solvable mod $[W]$} if either
$(u,v)_{\omega}=0$, or
there exist an explicit presentation
\begin{equation}
\label{composition_eq}
(u,v)_{\omega} = c_0(a_0[w_0]b_0) + c_1(a_1[w_1]b_1) + \cdots + c_{j}(a_j[w_j]b_j),
\end{equation}
where
(i) $a_jw_jb_j\prec \cdots \prec a_1w_1b_1\prec a_0w_0b_0 \prec \omega$ are words
in $L_{\alpha}$; (ii) $w_i \in W$, and $(a_i[w_i]b_i)$ is a regular bracketing respecting the right standard bracketing $[w_i], \; \forall i, \;0 \leq i \leq j$.
\end{definition}
One can find effectively whether a presentation of the form (\ref{composition_eq}) exists.
In fact the ambiguity is not solvable if and only if there exists a presentation  \[(u,v)_{\omega}= c_0[v_0] + \cdots + c_s[v_s], \quad \text{mod}\; J,\]
where $c_0 \neq 0,$ $\omega\succ v_0$, and
$v_0\succ \cdots \succ v_s$ are Lyndon atoms in $N \bigcap L_{\alpha}$.
In this case $[W]$ is not a Gr\"{o}bner-Shirshov basis for the Lie ideal $J$, and $W$ is not the obstruction set of the associative ideal $I= (J_{ass})$.

\section{The main results}
\label{sec:main results}

Throughout the paper we use the notation, definitions and facts from Section  \ref{sec:preliminaries}.

\begin{theorem}
\label{thm:thm1} 
Let $X = \{x< y\}$, or $X= \{x < y < z\}$. Suppose $(N,W)$ is a Lyndon pair in $X^*$, where  $N= \{l_1 > l_2 >\cdots > l_8\}$ is a connected set of Lyndon atoms of order $8$. Let $J=([W])_{Lie}$ be the Lie ideal of the free Lie algebra $Lie(X)$, generated by $[W]$, and let $I$ be the two sided ideal $I = ([W]_{ass})$ (considered as a set of "associative" elements of $K\asX$) in the free associative
algebra $K \asX$. Suppose
$\mathfrak{g}=Lie(X)/J$, so $U= U\mathfrak{g} = K \asX/I$ is the universal enveloping algebra of $\mathfrak{g}$.

The following conditions are equivalent.
\begin{enumerate}
\item 
\label{Main1}
For every $l \in N$ there is no 2-chain on $W$ which has the same multidegree as $l$.
\item 
\label{Main2}
The  Lyndon pair $(N, W)$ is standard, that is
 $[W]$ is a Gr\"{o}bner-Shirshov basis of the Lie ideal
$J= ([W])_{Lie}$.
\item 
\label{Main3}
The Lie algebra $\mathfrak{g}=Lie(X)/J$ is $8$-dimensional with a $K$- basis the set of bracketed 
Lyndon atoms $[N]$.
\item 
\label{Main4}
The set $[W]_{ass}$  is the reduced Gr\"{o}bner basis of the (associative) ideal $I = ([W]_{ass})$  (w.r.t. the ordering
    $\prec$ on $X^{*}$).
  In particular, the enveloping algebra $U= U\mathfrak{g} = K \asX/I$ is standard finitely presented.
\item
 \label{Main5}
$U$  has a Poincar\'{e}-Birkhoff-Witt type $K$-basis
\begin{equation}
\label{normalbasiseq}
\mathfrak{N}= \{l_1^{k_{1}}l_2^{k_{2}}\cdots
l_8^{k_{8}}\mid k_{i} \geq 0,  1 \leq i \leq
8\}. 
\end{equation} 
In particular, $U$ has
Hilbert series 
 \[H_U(t) = \prod_{1 \leq i \leq 8} \;  1/(1-t^{|l_i|}).\]
\end{enumerate}
Each of the above conditions implies that
the enveloping algebra $U= U\mathfrak{g} = K \asX/I$ is a standard finitely presented Artin-Schelter regular algebra of global dimension $8$ and polynomial growth of degree $8$.
\end{theorem}
\begin{proof}
(\ref{Main1}) $\Longrightarrow$ (\ref{Main2}). Suppose no 2-chain on $W$ has the same multidegree as some word $l$ in N. Then by \cite[Proposition 6.17.3]{GI22}
the set $[W]$  is a Gr\"{o}bner-Shirshov basis of the Lie ideal
$J= ([W])_{Lie}$.

(\ref{Main2}) $\Longrightarrow$ (\ref{Main1}). Assume now that $[W]$ is a Gr\"{o}bner-Shirshov basis of the Lie ideal
$J= ([W])_{Lie}$. Then no 2-chain on $W$ has the same multidegree as some word $l$ in $N$. Indeed, if we assume the contrary, then Proposition \ref{prop:prop1} (in the case of 2 generators), respectively, Proposition \ref{prop:prop2} (in the case of 3 generators) implies
that $[W]$ is not a Gr\"{o}bner-Shirshov basis of the Lie ideal
$J= ([W])_{Lie}$.

The equivalence of conditions  (\ref{Main2}), (\ref{Main3}), (\ref{Main4}), and (\ref{Main5}) follows from 
\cite[Proposition 6.15]{GI22}. 

It is known that the universal enveloping algebra $U= U\mathfrak{g}$ of a finite dimensional positively graded Lie algebra is an Artin-Schelter regular algebra of global dimension $\gldim U = \dim \mathfrak{g}$, see a direct proof in 
\cite[Theorem 2.1]{FlVa} which proves the last part of the theorem.
\end{proof}

Recall that a connected graded algebra A \emph{is Artin-Schelter regular} if it has finite global dimension d, finite Gelfand–Kirillov dimension (polynomial growth) and a Gorenstein property. AS regular algebras were introduced  and studied first in \cite{AS,ATV1, ATV2}.  The problem of classification of AS-regular algebras seems
to be difficult and remains open even for regular algebras of global
dimension $5$. AS-regular algebras with 3 generators and global dimension 4 are studied in \cite{Rogalski12}.
 The study of AS regular algebras, their
classification, and finding new classes of such algebras is one of
the basic problems in noncommutative algebraic geometry, see for example the survey \cite{Rogalski24}. Our result gives numerous examples of AS-regular algebras of global dimension 8 with three generators whose defining relations are explicitly given, see Section \ref{sec:threevarAS}.

\begin{corollary}
\label{cor:main}
A complete list of standard Lyndon pairs $(N,W)$ in two-variables, where $N$ is connected and has order $8$  is given in Table~\ref{tab:twovar-yes}, Section 4. It contains 26 standard Lyndon pairs.
A complete list of standard Lyndon pairs $(N,W)$ in three-variables, where $N$ is connected and has order $8$  is given in Table~\ref{tab:threevar-yes}, Section 6. It contains 194 standard Lyndon pairs. 
\end{corollary}

\begin{openquestion}
Suppose $(N, W)$ is a Lyndon pair in the alphabet $X$, where $N$ is connected. Assume that $N$ contains a word $l$ of multidegree $\alpha$ such that a 2-chain $\omega$ on $W$ has the same multidegree. Is it true that the ambiguity coming from the 2-chain $\omega$ is not solvable?
\end{openquestion}
The answer is positive for all pairs $(N,W)$ in 2 and 3 variables, with $|N| = 8$, see Proposition \ref{prop:prop1}  and Proposition \ref{prop:prop2} 
  and for all pairs $(N, W)$ in 2 variables, with $|N|= 6$ and $|N|= 7$, see Section 9, \cite{GI22}.

\section{Enumeration and Generation of Lyndon Pairs of Dimension $8$ in Two and Three Variables}

Using the characterization of Lyndon pairs given in \cite{GI22}, we enumerate the Lyndon pairs $(N,W)$ of dimension $d=8$ over the ordered alphabets
\[
X_2=\{x<y\},\qquad X_3=\{x<y<z\},
\]

\subsection{Generation of the Lyndon-word search space}
For $M\geq 1$, let $L_{\leq M}(X)=\bigcup_{m=1}^{M}L_m$ denote the set of Lyndon words over $X$ of length at most $M$, where $L_m$ is as in Definition-Notation~\ref{Lyndonworddef}. We use Duval's algorithm, \cite{Duval1988}, to generate $L_{\leq M}(X)$. It produces every such word exactly once and in lexicographic order. We include the pseudocode below. 

\begin{algorithm}
	\caption{Duval's Algorithm for Generating Lyndon Words \cite{Duval1988}}
	\label{alg:duval}
	\begin{algorithmic}[1]
		\Require{An ordered alphabet $X=\{x_0<x_1<\cdots<x_{q-1}\}$,
			maximal length $M$}
		\Ensure{All Lyndon words of length at most $M$ in lexicographic order}
		
		\State $w[1]\gets x_0$
		\State $i\gets 1$
		
		\Repeat
		\For{$j=1$ \textbf{to} $M-i$}
		\State $w[i+j]\gets w[j]$
		\EndFor
		
		\State output $w[1],\ldots,w[i]$
		
		\State $i\gets M$
		\While{$i>0$ \textbf{and} $w[i]=x_{q-1}$}
		\State $i\gets i-1$
		\EndWhile
		
		\If{$i>0$}
		\State $w[i]\gets \operatorname{succ}(w[i])$
		\EndIf
		\Until{$i=0$}
	\end{algorithmic}
\end{algorithm}

\subsection{Bound on the maximal length of Lyndon atoms}

Suppose $(N, W)$ is a Lyndon pair, with $|N| = d$ and $M = \max\{|u| | u \in  N\}$. If the class $\mathfrak C(X,W)$ contains the enveloping
algebra $U(\mathfrak g)$ of a graded Lie algebra $\mathfrak g$, then according to Proposition
5.11 in \cite{GI22} it follows that 
$M\leq d-|X|+1$.  \textcolor[rgb]{1.00,0.00,0.00}{In particular, for $d =8,  |X|=2$ we have $M\leq 7$, and for $d =8,  |X|=3$ we have $M\leq 6$. So for $d=8$ we obtain 
the sets}
\[
L_{\leq 7}(X_2)
\qquad\text{and}\qquad
L_{\leq 6}(X_3).
\]

\subsection{Enumeration of the sets of Lyndon atoms $N$}
The enumeration of the sets of Lyndon atoms $N$ presented here uses the
characterization of Lyndon pairs given by the first author, 
\cite{GI22} as well as the procedure described in
Remark~9.1 of~\cite{GI22}.
From Remark~3.13 and Proposition~3.14 of~\cite{GI22} it follows that  a finite set of Lyndon atoms  $N$ is
described by 
\[
\mathrm{C1}:\quad X\subseteq N,
\]
and
\[
\mathrm{C2}:\quad
v\sqsubseteq u,\ u\in N
\quad\Longrightarrow\quad
v\in N,
\]
where $u,v$ are Lyndon words.
Let $N'$ be a set of Lyndon atoms of
order $n+1$, and let $w=uv$ be an element of $N'$ of maximal length, with standard
factorization $w=(u,v)_r$. Given C2, $u,v\in N'$, and  $u,v\neq w$ they lie in
$N=N'\setminus\{w\}$; thus $N$ is a set of Lyndon atoms of order
$n$.  Let $N$ be a set of Lyndon atoms of order $n$ and
$u,v\in N$ with $u<v$. Then $w=uv$ is a Lyndon word
(\cite[Facts~3.5(2)]{GI22}), and if all proper Lyndon subwords of $w$
lie in $N$, then $N'=N\cup\{w\}$ is a set of Lyndon atoms of order
$n+1$, and every set of order $n+1$ is obtained in this way.
This construction is in the center of Algorithm~\ref{alg:generate_N}. Starting from $N_{|X|}=X$,
for each  pair $l_i<l_j$ in the current set, the algorithm considers every product of the type $w=l_il_j$.
If every proper Lyndon subword of $w$ already lies in
the set it adds $w$, and iterates until sets of cardinality $d$ are obtained.

\begin{algorithm}
	\caption{Recursive Enumeration of Candidate Atom Sets $N$}
	\label{alg:generate_N}
	\begin{algorithmic}[1]
		\Require{An ordered alphabet $X$, target dimension $d$, and the precomputed Lyndon-word search space $\mathcal{L}=L_{\leq M}(X)$}
		\Ensure{A collection $\mathcal{N}_d$ of all sets $N$ of $d$ Lyndon atoms satisfying C1 and C2}
		
		\State $\mathcal{N}_{|X|}\gets\emptyset$
		\State $N_0\gets X$ 
		\State $\mathcal{N}_{|X|}\gets\mathcal{N}_{|X|}\cup\{N_0\}$
		
		\For{$n=|X|\text{ to }d-1$}
		\State $\mathcal{N}_{n+1}\gets\emptyset$
		
		\For{each $N\in\mathcal{N}_n$}
		\State sort $N$ as $N=\{l_1<l_2<\cdots<l_n\}$
		
		\For{$i=1,\ldots,n-1$}
		\For{$j=i+1,\ldots,n$}
		\State $w\gets l_i l_j$
		\If{$|w|\leq M$}
		\State $\mathcal{S}_w\gets
		\{v\in\mathcal{L}:v\sqsubset w\}$
		\Comment{Proper Lyndon subwords of $w$}
		
		\If{$\mathcal{S}_w\subseteq N$}
		\State $\mathcal{N}_{n+1}\gets
		\mathcal{N}_{n+1}\cup\{N\cup\{w\}\}$
		\EndIf
		\EndIf
		\EndFor
		\EndFor
		\EndFor
		\EndFor
		
		\State \Return $\mathcal{N}_d$
	\end{algorithmic}
\end{algorithm}

\subsection{Connectedness of the sets $N$}
For Lyndon pairs $(N,W)$ such that the class $\mathfrak C(X,W)$ contains the enveloping
algebra $U(\mathfrak g)$ of a Lie algebra $\mathfrak g$, Proposition
5.11 in \cite{GI22} implies that the set $N$ is \emph{connected}. That is
$N$ contains an atom of every length up to its maximal atom length, see  Definition~\ref{connect_def}. Equivalently, for
 $D(N)=\{|u|:u\in N\}$ and $m=\max D(N)$, $N$ is connected \emph{iff} $\{1,\ldots,m\}\subseteq D(N)$.
This condition for connectedness is used in the algorithm below to check whether a set $N$ is connected.

\begin{algorithm}
	\caption{Connectedness Filter for Candidate Set $N$}
	\label{alg:connectedness}
	\begin{algorithmic}[1]
		\Require{A candidate set of Lyndon atoms $N$}
		\Ensure{\textbf{true} if $N$ is connected, \textbf{false} otherwise}
		\State $D \gets \{|u| : u \in N\}$ \Comment{Set of degrees present in $N$}
		\State $m \gets \max(D)$
		\For{$s=1\text{ to }m$}
		\If{$s \notin D$}
		\State \Return \textbf{false}
		\EndIf
		\EndFor
		\State \Return \textbf{true}
	\end{algorithmic}
\end{algorithm}

\subsection{Construction of the antichain $W$}
By the duality described in Subsection~\ref{sec:canonical-duality}, every set $N$ satisfying
C1 and C2 uniquely determines an antichain $W=W(N)$ which is maximal for $L\setminus N$.
Namely,
\[
w\in W(N)
\quad\Longleftrightarrow\quad
w\notin N \text{ and every proper Lyndon subword of } w \text{ belongs to } N.
\]
Algorithm~\ref{alg:generate_W} implements this criterion.

\begin{algorithm}
	\caption{Construction of the Antichain $W(N)$}
	\label{alg:generate_W}
	\begin{algorithmic}[1]
		\Require{A set of Lyndon atoms $N$ and the Lyndon-word search space $\mathcal{L}$}
		\Ensure{The corresponding antichain $W(N)$}
		\State $W\gets\emptyset$
		\For{each Lyndon word $w\in\mathcal{L}$}
		\If{$w\notin N$}
		\State $\mathcal{S}_w\gets \{v\in\mathcal{L}:v\sqsubset w\}$ \Comment{Proper Lyndon subwords of $w$}
		\If{$\mathcal{S}_w\subseteq N$}
		\State $W\gets W\cup\{w\}$
		\EndIf
		\EndIf
		\EndFor
		\State \Return $W$
	\end{algorithmic}
\end{algorithm}

\section{Two generated AS--Regular algebras of global dimension 8 occurring as enveloping of standard monomial Lie Algebras}
\label{sec:twovarAS}

We collect here all $26$ pairs $(N,W)$ from the two-variable classification with $|N|=8$ for which $[W]$ forms a Gr\"obner--Shirshov basis of the Lie ideal generated by $[W]$, i.e.\ the basis (Yes) cases. These are exactly the Lyndon pairs, such that for every $l \in N$ there is no 2-chain on $W$ which has the same multidegree as $l$.  The original pair numbering and the sets $N$ and $W$ are retained from the source classification; pairs $1$ and $38$ correspond to the filiform Lie algebra $F_8$, and pairs $2$ and $37$ to the filiform Lie algebra $Q_8$.

\begin{theorem}
For each of the standard Lyndon pairs $(N, W)$ given in the table below the corresponding universal enveloping algebra 
$U= U\mathfrak{g}$ is an s.f.p. two-generated Artin-Schelter regular algebra of global dimension $8$.
\end{theorem}

\begingroup
\footnotesize
\setlength{\tabcolsep}{4pt}
\renewcommand{\arraystretch}{1.12}
\begin{longtable}{|p{0.9cm}|p{0.43\textwidth}|p{0.43\textwidth}|}
\caption{Standard Lyndon pairs $(N,W)$ in two variables, $|N|=8$ (26 pairs).}\label{tab:twovar-yes}\\
\hline
\hline
\centering\textbf{Pair} & \multicolumn{1}{|p{0.415\textwidth}|}{\centering\textbf{$N$}} & \multicolumn{1}{p{0.415\textwidth}|}{\centering\textbf{$W$}} \\
\hline
\hline
$1$ \textbf{F8} & \multicolumn{2}{|p{0.85\textwidth}|}{\begin{tabular}[t]{@{}p{0.415\textwidth}|p{0.415\textwidth}@{}}\raggedright $\begin{array}{@{}l@{}}\{x, xxxxxxy, xxxxxy, xxxxy,\\[-1mm]xxxy, xxy, xy, y\}\end{array}$ & \raggedright $\begin{array}{@{}l@{}}\{xxxxxxxy, xxxxxxyxxxxxy,\\[-1mm]xxxxxyxxxxy,\\[-1mm]xxxxyxxxy,\\[-1mm]xxxyxxy,\\[-1mm]xxyxy, xyy\}\end{array}$\end{tabular}} \\
\hline
$2$ \textbf{Q8} & \multicolumn{2}{|p{0.85\textwidth}|}{\begin{tabular}[t]{@{}p{0.415\textwidth}|p{0.415\textwidth}@{}}\raggedright $\begin{array}{@{}l@{}}\{x, xxxxxy, xxxxy, xxxy,\\[-1mm]xxxyxxy, xxy, xy, y\}\end{array}$ & \raggedright $\begin{array}{@{}l@{}}\{xxxxxxy, xxxxyxxy, xxxxxyxxxxy,\\[-1mm]xxxxyxxxy,\\[-1mm]xxxyxxxyxxy,\\[-1mm]xxxyxxyxxy,\\[-1mm]xxyxy, xyy\}\end{array}$\end{tabular}} \\
\hline
$3$ & \multicolumn{2}{|p{0.85\textwidth}|}{\begin{tabular}[t]{@{}p{0.415\textwidth}|p{0.415\textwidth}@{}}\raggedright $\begin{array}{@{}l@{}}\{x, xxxxxy, xxxxy, xxxy,\\[-1mm]xxy, xxyxy, xy, y\}\end{array}$ & \raggedright $\begin{array}{@{}l@{}}\{xxxxxxy, xxxyxy, xxxxxyxxxxy,\\[-1mm]xxxxyxxxy,\\[-1mm]xxxyxxy,\\[-1mm]xxyxxyxy, xxyxyxy, xyy\}\end{array}$\end{tabular}} \\
\hline
$4$ & \multicolumn{2}{|p{0.85\textwidth}|}{\begin{tabular}[t]{@{}p{0.415\textwidth}|p{0.415\textwidth}@{}}\raggedright $\begin{array}{@{}l@{}}\{x, xxxxy, xxxy, xxxyxy,\\[-1mm]xxy, xxyxy, xy, y\}\end{array}$ & \raggedright $\begin{array}{@{}l@{}}\{xxxxxy, xxxxyxy, xxxxyxxxy,\\[-1mm]xxxyxxxyxy, xxxyxxy,\\[-1mm]xxxyxyxxy, xxyxxyxy,\\[-1mm]xxyxyxy, xyy\}\end{array}$\end{tabular}} \\
\hline
$7$ & \multicolumn{2}{|p{0.85\textwidth}|}{\begin{tabular}[t]{@{}p{0.415\textwidth}|p{0.415\textwidth}@{}}\raggedright $\begin{array}{@{}l@{}}\{x, xxxxxy, xxxxy, xxxy,\\[-1mm]xxy, xy, xyy, y\}\end{array}$ & \raggedright $\begin{array}{@{}l@{}}\{xxxxxxy, xxyy, xxxxxyxxxxy,\\[-1mm]xxxxyxxxy,\\[-1mm]xxxyxxy,\\[-1mm]xxyxy, xyxyy, xyyy\}\end{array}$\end{tabular}} \\
\hline
$8$ & \multicolumn{2}{|p{0.85\textwidth}|}{\begin{tabular}[t]{@{}p{0.415\textwidth}|p{0.415\textwidth}@{}}\raggedright $\begin{array}{@{}l@{}}\{x, xxxxy, xxxy, xxy,\\[-1mm]xxyxy, xy, xyy, y\}\end{array}$ & \raggedright $\begin{array}{@{}l@{}}\{xxxxxy, xxxyxy, xxyy,\\[-1mm]xxxxyxxxy,\\[-1mm]xxxyxxy,\\[-1mm]xxyxxyxy,\\[-1mm]xxyxyxy,\\[-1mm]xyxyy, xyyy\}\end{array}$\end{tabular}} \\
\hline
$10$ & \multicolumn{2}{|p{0.85\textwidth}|}{\begin{tabular}[t]{@{}p{0.415\textwidth}|p{0.415\textwidth}@{}}\raggedright $\begin{array}{@{}l@{}}\{x, xxxxy, xxxy, xxy,\\[-1mm]xxyy, xy, xyy, y\}\end{array}$ & \raggedright $\begin{array}{@{}l@{}}\{xxxxxy, xxxyy, xxxxyxxxy,\\[-1mm]xxxyxxy,\\[-1mm]xxyxxyy, xxyyxy,\\[-1mm]xyxyy, xyyy, xxyxy\}\end{array}$\end{tabular}} \\
\hline
$11$ & \multicolumn{2}{|p{0.85\textwidth}|}{\begin{tabular}[t]{@{}p{0.415\textwidth}|p{0.415\textwidth}@{}}\raggedright $\begin{array}{@{}l@{}}\{x, xxxy, xxxyy, xxy,\\[-1mm]xxyy, xy, xyy, y\}\end{array}$ & \raggedright $\begin{array}{@{}l@{}}\{xxxxy, xxxyxxxyy, xxxyxxy,\\[-1mm]xxxyyxxy,\\[-1mm]xxyxxyy,\\[-1mm]xxyyxy,\\[-1mm]xyxyy, xyyy, xxyxy\}\end{array}$\end{tabular}} \\
\hline
$12$ & \multicolumn{2}{|p{0.85\textwidth}|}{\begin{tabular}[t]{@{}p{0.415\textwidth}|p{0.415\textwidth}@{}}\raggedright $\begin{array}{@{}l@{}}\{x, xxxy, xxy, xxyxy,\\[-1mm]xxyy, xy, xyy, y\}\end{array}$ & \raggedright $\begin{array}{@{}l@{}}\{xxxxy, xxxyxy, xxxyy, xxxyxxy,\\[-1mm]xxyxxyxy,\\[-1mm]xxyxxyy, xxyxyxxyy,\\[-1mm]xxyyxy,\\[-1mm]xyxyy, xyyy, xxyxyxy\}\end{array}$\end{tabular}} \\
\hline
$16$ & \multicolumn{2}{|p{0.85\textwidth}|}{\begin{tabular}[t]{@{}p{0.415\textwidth}|p{0.415\textwidth}@{}}\raggedright $\begin{array}{@{}l@{}}\{x, xxxy, xxy, xxyy,\\[-1mm]xy, xyxyy, xyy, y\}\end{array}$ & \raggedright $\begin{array}{@{}l@{}}\{xxxxy, xxxyy,\\[-1mm]xxxyxxy, xxyxxyy,\\[-1mm]xxyxy, xxyyxy, xyxyxyy,\\[-1mm]xyxyyxyy, xyyy\}\end{array}$\end{tabular}} \\
\hline
$17$ & \multicolumn{2}{|p{0.85\textwidth}|}{\begin{tabular}[t]{@{}p{0.415\textwidth}|p{0.415\textwidth}@{}}\raggedright $\begin{array}{@{}l@{}}\{x, xxy, xxyxy, xxyy,\\[-1mm]xy, xyxyy, xyy, y\}\end{array}$ & \raggedright $\begin{array}{@{}l@{}}\{xxxy, xxyxyy, xxyxxyxy,\\[-1mm]xxyxxyy, xxyxyxxyy,\\[-1mm]xxyxyxy,\\[-1mm]xyxyxyy, xyxyyxyy,\\[-1mm]xyyy, xxyyxy\}\end{array}$\end{tabular}} \\
\hline
$19$ & \multicolumn{2}{|p{0.85\textwidth}|}{\begin{tabular}[t]{@{}p{0.415\textwidth}|p{0.415\textwidth}@{}}\raggedright $\begin{array}{@{}l@{}}\{x, xxxxy, xxxy, xxy,\\[-1mm]xy, xyy, xyyy, y\}\end{array}$ & \raggedright $\begin{array}{@{}l@{}}\{xxxxxy, xxyy, xxxxyxxxy,\\[-1mm]xxxyxxy,\\[-1mm]xxyxy, xyxyy,\\[-1mm]xyyxyyy, xyyyy\}\end{array}$\end{tabular}} \\
\hline
$20$ & \multicolumn{2}{|p{0.85\textwidth}|}{\begin{tabular}[t]{@{}p{0.415\textwidth}|p{0.415\textwidth}@{}}\raggedright $\begin{array}{@{}l@{}}\{x, xxxy, xxy, xxyxy,\\[-1mm]xy, xyy, xyyy, y\}\end{array}$ & \raggedright $\begin{array}{@{}l@{}}\{xxxxy, xxxyxy, xxyy, xxxyxxy,\\[-1mm]xxyxxyxy,\\[-1mm]xxyxyxy, xyxyy,\\[-1mm]xyyxyyy, xyyyy\}\end{array}$\end{tabular}} \\
\hline
$21$ & \multicolumn{2}{|p{0.85\textwidth}|}{\begin{tabular}[t]{@{}p{0.415\textwidth}|p{0.415\textwidth}@{}}\raggedright $\begin{array}{@{}l@{}}\{x, xxxy, xxy, xxyy,\\[-1mm]xy, xyy, xyyy, y\}\end{array}$ & \raggedright $\begin{array}{@{}l@{}}\{xxxxy, xxxyy, xxyyy, xxxyxxy,\\[-1mm]xxyxxyy,\\[-1mm]xxyxy, xxyyxy, xyxyy,\\[-1mm]xyyxyyy, xyyyy\}\end{array}$\end{tabular}} \\
\hline
$22$ & \multicolumn{2}{|p{0.85\textwidth}|}{\begin{tabular}[t]{@{}p{0.415\textwidth}|p{0.415\textwidth}@{}}\raggedright $\begin{array}{@{}l@{}}\{x, xxy, xxyxy, xxyy,\\[-1mm]xy, xyy, xyyy, y\}\end{array}$ & \raggedright $\begin{array}{@{}l@{}}\{xxxy, xxyyy, xxyxxyxy, xxyxxyy,\\[-1mm]xxyxyxxyy,\\[-1mm]xxyxyxy, xxyyxy, xyxyy,\\[-1mm]xyyxyyy, xyyyy\}\end{array}$\end{tabular}} \\
\hline
$23$ & \multicolumn{2}{|p{0.85\textwidth}|}{\begin{tabular}[t]{@{}p{0.415\textwidth}|p{0.415\textwidth}@{}}\raggedright $\begin{array}{@{}l@{}}\{x, xxy, xxyy, xxyyy,\\[-1mm]xy, xyy, xyyy, y\}\end{array}$ & \raggedright $\begin{array}{@{}l@{}}\{xxxy, xxyxxyy, xxyxy,\\[-1mm]xxyyxxyyy,\\[-1mm]xyxyy, xyyxyyy, xxyyxy,\\[-1mm]xxyyyxy, xyyyy\}\end{array}$\end{tabular}} \\
\hline
$24$ & \multicolumn{2}{|p{0.85\textwidth}|}{\begin{tabular}[t]{@{}p{0.415\textwidth}|p{0.415\textwidth}@{}}\raggedright $\begin{array}{@{}l@{}}\{x, xxxy, xxy, xy, xyxyy,\\[-1mm]xyy, xyyy, y\}\end{array}$ & \raggedright $\begin{array}{@{}l@{}}\{xxxxy, xxyy, xxxyxxy,\\[-1mm]xxyxy,\\[-1mm]xyxyxyy, xyxyyy, xyxyyxyy,\\[-1mm]xyyxyyy, xyyyy\}\end{array}$\end{tabular}} \\
\hline
$26$ & \multicolumn{2}{|p{0.85\textwidth}|}{\begin{tabular}[t]{@{}p{0.415\textwidth}|p{0.415\textwidth}@{}}\raggedright $\begin{array}{@{}l@{}}\{x, xxy, xxyy, xy, xyxyy,\\[-1mm]xyy, xyyy, y\}\end{array}$ & \raggedright $\begin{array}{@{}l@{}}\{xxxy, xxyyy, xxyxxyy,\\[-1mm]xxyxy, xxyyxy, xyxyxyy,\\[-1mm]xyxyyy, xyxyyxyy,\\[-1mm]xyyxyyy, xyyyy\}\end{array}$\end{tabular}} \\
\hline
$30$ & \multicolumn{2}{|p{0.85\textwidth}|}{\begin{tabular}[t]{@{}p{0.415\textwidth}|p{0.415\textwidth}@{}}\raggedright $\begin{array}{@{}l@{}}\{x, xxxy, xxy, xy, xyy,\\[-1mm]xyyy, xyyyy, y\}\end{array}$ & \raggedright $\begin{array}{@{}l@{}}\{xxxxy, xxyy, xxxyxxy,\\[-1mm]xxyxy, xyxyy, xyyxyyy,\\[-1mm]xyyyxyyyy, xyyyyy\}\end{array}$\end{tabular}} \\
\hline
$32$ & \multicolumn{2}{|p{0.85\textwidth}|}{\begin{tabular}[t]{@{}p{0.415\textwidth}|p{0.415\textwidth}@{}}\raggedright $\begin{array}{@{}l@{}}\{x, xxy, xxyy, xy, xyy,\\[-1mm]xyyy, xyyyy, y\}\end{array}$ & \raggedright $\begin{array}{@{}l@{}}\{xxxy, xxyyy, xxyxxyy,\\[-1mm]xxyxy, xxyyxy,\\[-1mm]xyxyy, xyyxyyy,\\[-1mm]xyyyxyyyy, xyyyyy\}\end{array}$\end{tabular}} \\
\hline
$33$ & \multicolumn{2}{|p{0.85\textwidth}|}{\begin{tabular}[t]{@{}p{0.415\textwidth}|p{0.415\textwidth}@{}}\raggedright $\begin{array}{@{}l@{}}\{x, xxy, xy, xyxyy, xyy,\\[-1mm]xyyy, xyyyy, y\}\end{array}$ & \raggedright $\begin{array}{@{}l@{}}\{xxxy, xxyy, xxyxy, xyxyxyy,\\[-1mm]xyxyyy, xyyxyyy,\\[-1mm]xyyyxyyyy, xyyyyy, xyxyyxyy\}\end{array}$\end{tabular}} \\
\hline
$34$ & \multicolumn{2}{|p{0.85\textwidth}|}{\begin{tabular}[t]{@{}p{0.415\textwidth}|p{0.415\textwidth}@{}}\raggedright $\begin{array}{@{}l@{}}\{x, xy, xyxyy, xyxyyy,\\[-1mm]xyy, xyyy, xyyyy, y\}\end{array}$ & \raggedright $\begin{array}{@{}l@{}}\{xxy, xyxyxyy, xyxyyxyxyyy,\\[-1mm]xyxyyxyy, xyxyyyxyy,\\[-1mm]xyxyyyy, xyyxyyy,\\[-1mm]xyyyxyyyy, xyyyyy\}\end{array}$\end{tabular}} \\
\hline
$35$ & \multicolumn{2}{|p{0.85\textwidth}|}{\begin{tabular}[t]{@{}p{0.415\textwidth}|p{0.415\textwidth}@{}}\raggedright $\begin{array}{@{}l@{}}\{x, xxy, xy, xyy, xyyy,\\[-1mm]xyyyy, xyyyyy, y\}\end{array}$ & \raggedright $\begin{array}{@{}l@{}}\{xxxy, xxyy, xxyxy, xyxyy,\\[-1mm]xyyxyyy, xyyyxyyyy,\\[-1mm]xyyyyyy, xyyyyxyyyyy\}\end{array}$\end{tabular}} \\
\hline
$36$ & \multicolumn{2}{|p{0.85\textwidth}|}{\begin{tabular}[t]{@{}p{0.415\textwidth}|p{0.415\textwidth}@{}}\raggedright $\begin{array}{@{}l@{}}\{x, xy, xyxyy, xyy, xyyy,\\[-1mm]xyyyy, xyyyyy, y\}\end{array}$ & \raggedright $\begin{array}{@{}l@{}}\{xxy, xyxyxyy, xyxyyy, xyxyyxyy,\\[-1mm]xyyxyyy, xyyyxyyyy,\\[-1mm]xyyyyxyyyyy, xyyyyyy\}\end{array}$\end{tabular}} \\
\hline
$37$ \textbf{Q8} & \multicolumn{2}{|p{0.85\textwidth}|}{\begin{tabular}[t]{@{}p{0.415\textwidth}|p{0.415\textwidth}@{}}\raggedright $\begin{array}{@{}l@{}}\{x, xy, xyy, xyyxyyy, xyyy,\\[-1mm]xyyyy, xyyyyy, y\}\end{array}$ & \raggedright $\begin{array}{@{}l@{}}\{xxy, xyxyy, xyyxyyxyyy,\\[-1mm]xyyxyyyy, xyyxyyyxyyy,\\[-1mm]xyyyyxyyyyy,\\[-1mm]xyyyyyy, xyyyxyyyy\}\end{array}$\end{tabular}} \\
\hline
$38$ \textbf{F8} & \multicolumn{2}{|p{0.85\textwidth}|}{\begin{tabular}[t]{@{}p{0.415\textwidth}|p{0.415\textwidth}@{}}\raggedright $\begin{array}{@{}l@{}}\{x, xy, xyy, xyyy, xyyyy,\\[-1mm]xyyyyy, xyyyyyy, y\}\end{array}$ & \raggedright $\begin{array}{@{}l@{}}\{xxy, xyxyy, xyyxyyy, xyyyxyyyy,\\[-1mm]xyyyyxyyyyy, xyyyyyxyyyyyy,\\[-1mm]xyyyyyyy\}\end{array}$\end{tabular}} \\
\hline
\end{longtable}
\endgroup

\section{The Lyndon pairs in two variables which are not standard}
\label{sec:twovar-no-table}

In this section we study the Lyndon pairs $(N,W)$ in two variables, where $N$ is connected, has order 8 and $[W]$ is not   a Gr\"{o}bner-Shirshov basis of the Lie ideal
$J= ([W])_{Lie}$.
\begin{proposition}
\label{prop:prop1}
In notation as above. Suppose $(N, W)$ is a Lyndon pair in the alphabet $X =\{x< y\}$, where $N$ is a connected set of order $|N|= 8$.
If $N$ contains a word $l$ of multidegree $\alpha$ such that a 2-chain $\omega$ on $W$ has the same multidegree
then the Lie ideal $J = ([W])_{Lie}$ contains the standard bracketing $[l]$ of $l$, and therefore $[W]$ is not a Gr\"{o}bner-Shirshov basis of the Lie ideal
$J= ([W])_{Lie}$.
\end{proposition}
\begin{proof}
Table~\ref{tab:twovar-no} at the end of the section contains all pairs $(N,W)$ which satisfy the hypothesis of the proposition, there are 12 such pairs.
We prove below a list of  formulas which exhaust all possible cases occurring in the table. 
\begin{enumerate}
\item 
Formula 1

\noindent Pairs: 14, 15 

The pairs are characterized by
\[xyxyy \in N \qquad u= xxyy, v = xyyy\in W\qquad \omega = (xxyy)y =x(xyyy).\]
Present the Lie element $[[xxyy],y]$ as a linear combination of standard bracketed Lyndon words:
\begin{equation}
\label{eq:formula1var1}
[[xxyy],y]= [xyxyy]+ [x,[xyyy]].
\end{equation}
This implies
\begin{equation}
\label{eq:formula1var2}
\begin{array}{ll}
(u,v)_{\omega} &= [[xxyy],y]-[x,[xyyy]]\\
               &=  [xyxyy]+[x,[xyyy]]-[x,[xyyy]]= [xyxyy] \in J.
\end{array}
\end{equation}
Therefore $xyxyy$ can not be a Lyndon atom 
so $[W]$ is not a Gr\"{o}bner-Shirshov basis.

\item 
\label{Formula3}
Formula 2

\noindent Pairs: 25, 31 

The pairs are characterized by
\[xxyxy \in N \qquad u= xxxy, v = xxyy\in W\qquad \omega = (xxxy)y =x(xxyy)\]
One has 
\begin{equation}
\label{eq:formula2var1}
[[xxxy],y]= [xy,xxy]+ [x,[xxyy]]= -[xxy, xy] +[xxxyy]
\end{equation}

Therefore
\begin{equation}
\label{eq:formula2var2}
(u,v)_{\omega} = -[xxy, xy] +[x, [xxyy]]-[x,[xxyy]]= -[xxyxy]\in J.
\end{equation}
This contradicts $xxyxy\in N$,
hence $[W]$ is not a Gr\"{o}bner-Shirshov basis.

\item 
Formula 3

\noindent Pairs: 5,  6, 9 

The pairs 5 and 6 are characterized by
\[xxxyxy \in N \qquad u= xxxxy, v = xyy\in W\qquad \omega = (xxxxy)y =xxx(xyy).\]
Pair 9 is characterized by
\[xxxyxy \in N \qquad u= xxxxy, v = xxyy\in W\qquad \omega = (xxxxy)y =xx(xxyy).\]
In both cases $\omega=xxxxyy$ and $(u,v)_{\omega}=[[xxxxy],y]-[xxxxyy]$, so the computation below applies to all three pairs.

\begin{equation}
\label{eq:formula3var1}
\begin{array}{ll}
[[x x x x y], y] &= [[x, [x x x y]], y] 
		= [[x y], [x x x y]] + [x, [[x x x y], y]]  \\
		& = -[ [x x x y], [x y ]] + [x, [[x y], [x x y]]] + [x, [x , [x x y y]]] \\
		& = -[ [x x x y], [x y ]] -  [x, [ [x x y], [x y]]] + [x x x x y y] \\
		&= - 2[ [x x x y], [x y ]] + [x x x x y y].
\end{array} 
\end{equation}
Hence the ambiguity coming from $\omega$ gives
\begin{equation}
\label{eq:formula3var2}
 (u, v)_{\omega} = [[x x x x y], y] -[x x x x y y] 
		= - 2[ [x x x y], [x y ]] = - 2[x x x y x y]\in J.
\end{equation}
By hypothesis $xxxyxy\in N$ is a Lyndon atom and therefore $[W]$ is not a Gr\"{o}bner-Shirshov basis.

\item 
\label{Formula4}
Formula 4

\noindent Pairs: 27, 28, 29 

Pairs 28 and 29 are characterized by
\[xyxyyy \in N \qquad u= xxy, v = xyyyy\in W\qquad \omega = (xxy)yyy =x(xyyyy).\]
Pair 27 is characterized by 
\[xyxyyy \in N \qquad u= xxyy, v = xyyyy\in W\qquad \omega = (xxyy)yy =x(xyyyy).\]
Now the equality $[[xxy],y]=[xxyy]$ is used to compute
\begin{equation}
\label{eq:formula4var1}
\begin{array}{lll} 
[[[[xxy]y],y],y]&=&[[[xxyy],y],y]\\
               &=&[[xyxyy],y]+[[x,[xyyy]],y]\\
               &=&[[xy],[xyyy]]+[[xy],[xyyy]]+[x,[xyyyy]]\\     
              &=& 2[[xy],[xyyy]]+[xxyyyy].
              \end{array}
              \end{equation}
Therefore in each case the ambiguity coming from $\omega$ gives
\begin{equation}
\label{eq:formula4var2}
(u,v)_{\omega}= [[[xxyy],y],y] - [xxyyyy]= 2[xyxyyy]\in J.
\end{equation}
By hypothesis $xyxyyy\in N$ is a Lyndon atom and therefore $[W]$ is not a Gr\"{o}bner-Shirshov basis. 
\item 
Formula 5

\noindent Pairs: 13, 18
 
These pairs are characterized by
\[xxyyxy \in N\qquad u= xxxy, v =xyyy \in W\qquad \omega=(xxxy)yy=xx(xyyy).\]
We first present the Lie element $[[[xxxy],y],y]$ as a linear combination of standard bracketed Lyndon words.
\[
\begin{array}{lll}
[[[xxxy],y],y] &=&[[xy, xxy],y]+[[x,[xxy,y]],y]\\
             &=&([[xy,y], [xxy]]+ [[xy], [xxy,y]])+    ([[xy],[xxy,y]]+[x, [[xxyy],y]])\\
             &=&(-[[xxy], [xyy]]-[[xxyy],[xy]])\\
             & &- [[xxyy],[xy]]+[x,[xyxyy]]+[x, [[x[xyy],y]]]\\
             &=&(-[[x,[xyy]],[xy]], -[x,[xy,xyy]]-[[xxyy],xy])\\
             & &- [[xxyy],[xy]]+[x,[xyxyy]]+[x, [[x[xyy],y]]]\\  
             &=&-3[[xxyy],[xy]] -[x,[[xy],[xyy]]]+[x,[[xy],[xyy]]]+[x,[[xy],[xyy]]]\\
             &=&-3[[xxyy],[xy]] +[x, [x,[xyyy]]].
             \end{array}
             \]
Next we compute the corresponding ambiguity
\[(u,v)_{\omega}=[[[xxxy],y],y] - [x, [x,[xyyy]]]= -3[[xxyy],[xy]] \in J. \]
 It follows that $[xxyyxy]\in J$, therefore the word $xxyyxy$ can not be a Lyndon atom, and so $[W]$ is not a Gr\"{o}bner-Shirshov basis of the Lie ideal
$J= ([W])_{Lie}$.

 \end{enumerate}
\end{proof}
 All $12$  pairs $(N,W)$, studied above exhaust Table~\ref{tab:twovar-no}, they are grouped by the formula number that accounts for the incompatibility $l\in N$ and $[l] \in J$ which holds for the given Lyndon pair.


\begingroup
\footnotesize
\setlength{\tabcolsep}{4pt}
\renewcommand{\arraystretch}{1.12}
\begin{longtable}{|p{0.9cm}|p{0.43\textwidth}|p{0.43\textwidth}|}
\caption{Non-standard Lyndon pairs $(N,W)$ in two variables, $|N|=8$ (12 pairs).}\label{tab:twovar-no}\\
\hline
\hline
\multicolumn{2}{|p{0.52\textwidth}|}{\textbf{Formula 1:}\quad \begin{minipage}[t]{0.5\textwidth}\textbf{2-chain:}\\[1mm]$u=xxyy$\\[-1mm]$v=xyyy\in W$\\[-1mm]$\omega=(xxyy)y=x(xyyy)$\end{minipage}} & \begin{minipage}[t]{0.36\textwidth}\textbf{Incompatibility:}\\[1mm]$xyxyy\in N,\ [xyxyy]\in J$\end{minipage} \\
\hline
\centering\textbf{Pair} & \multicolumn{1}{|p{0.436\textwidth}|}{\centering\textbf{$N$}} & \multicolumn{1}{p{0.436\textwidth}|}{\centering\textbf{$W$}} \\
\hline
$14$ & \multicolumn{2}{|p{0.85\textwidth}|}{\begin{tabular}[t]{@{}p{0.415\textwidth}|p{0.415\textwidth}@{}}\raggedright $\begin{array}{@{}l@{}}\{x, xxxxy, xxxy, xxy,\\[-1mm]xy, xyxyy, xyy, y\}\end{array}$ & \raggedright $\begin{array}{@{}l@{}}\{xxxxxy, xxyy, xxxxyxxxy,\\[-1mm]xxxyxxy,\\[-1mm]xxyxy, xyxyxyy,\\[-1mm]xyxyyxyy, xyyy\}\end{array}$\end{tabular}} \\
\hline
$15$ & \multicolumn{2}{|p{0.85\textwidth}|}{\begin{tabular}[t]{@{}p{0.415\textwidth}|p{0.415\textwidth}@{}}\raggedright $\begin{array}{@{}l@{}}\{x, xxxy, xxy, xxyxy,\\[-1mm]xy, xyxyy, xyy, y\}\end{array}$ & \raggedright $\begin{array}{@{}l@{}}\{xxxxy, xxxyxy, xxyxyy,\\[-1mm]xxyy, xxxyxxy,\\[-1mm]xxyxxyxy,\\[-1mm]xxyxyxy,\\[-1mm]xyxyxyy, xyxyyxyy,\\[-1mm]xyyy\}\end{array}$\end{tabular}} \\
\hline
\multicolumn{2}{|p{0.52\textwidth}|}{\textbf{Formula 2:}\quad \begin{minipage}[t]{0.5\textwidth}\textbf{2-chain:}\\[1mm]$u=xxxy$\\[-1mm]$v=xxyy\in W$\\[-1mm]$\omega=(xxxy)y=x(xxyy)$\end{minipage}} & \begin{minipage}[t]{0.36\textwidth}\textbf{Incompatibility:}\\[1mm]$xxyxy\in N, \ [xxyxy]\in J$\end{minipage} \\
\hline
\centering\textbf{Pair} & \multicolumn{1}{|p{0.436\textwidth}|}{\centering\textbf{$N$}} & \multicolumn{1}{p{0.436\textwidth}|}{\centering\textbf{$W$}} \\
\hline
$25$ & \multicolumn{2}{|p{0.85\textwidth}|}{\begin{tabular}[t]{@{}p{0.415\textwidth}|p{0.415\textwidth}@{}}\raggedright $\begin{array}{@{}l@{}}\{x, xxy, xxyxy, xy, xyxyy,\\[-1mm]xyy, xyyy, y\}\end{array}$ & \raggedright $\begin{array}{@{}l@{}}\{xxxy, xxyxyy, xxyy, xxyxxyxy,\\[-1mm]xxyxyxy, xyxyxyy,\\[-1mm]xyxyyy, xyxyyxyy,\\[-1mm]xyyxyyy, xyyyy\}\end{array}$\end{tabular}} \\
\hline
$31$ & \multicolumn{2}{|p{0.85\textwidth}|}{\begin{tabular}[t]{@{}p{0.415\textwidth}|p{0.415\textwidth}@{}}\raggedright $\begin{array}{@{}l@{}}\{x, xxy, xxyxy, xy, xyy,\\[-1mm]xyyy, xyyyy, y\}\end{array}$ & \raggedright $\begin{array}{@{}l@{}}\{xxxy, xxyy, xxyxxyxy,\\[-1mm]xxyxyxy, xyxyy, xyyxyyy,\\[-1mm]xyyyxyyyy, xyyyyy\}\end{array}$\end{tabular}} \\
\hline
\multicolumn{2}{|p{0.52\textwidth}|}{\textbf{Formula 3:}\quad \begin{minipage}[t]{0.5\textwidth}\textbf{2-chain:}\\[1mm]$u=xxxxy$\\[-1mm]$v=xyy\in W$ (pairs 5, 6)\\[-1mm]$v=xxyy\in W$ (pair 9)\\[-1mm]$\omega=(xxxxy)y=xxxxyy$\end{minipage}} & \begin{minipage}[t]{0.36\textwidth}\textbf{Incompatibility:}\\[1mm]$xxxyxy \in N,\ [xxxyxy]\in J$\end{minipage} \\
\hline
\centering\textbf{Pair} & \multicolumn{1}{|p{0.436\textwidth}|}{\centering\textbf{$N$}} & \multicolumn{1}{p{0.436\textwidth}|}{\centering\textbf{$W$}} \\
\hline
$5$ & \multicolumn{2}{|p{0.85\textwidth}|}{\begin{tabular}[t]{@{}p{0.415\textwidth}|p{0.415\textwidth}@{}}\raggedright $\begin{array}{@{}l@{}}\{x, xxxy, xxxyxxy, xxxyxy,\\[-1mm]xxy, xxyxy, xy, y\}\end{array}$ & \raggedright $\begin{array}{@{}l@{}}\{xxxxy, xxxyxxxyxxy, xxxyxxxyxy,\\[-1mm]xxxyxxyxxxyxy, xxxyxxyxxy,\\[-1mm]xxxyxyxxy,\\[-1mm]xxyxxyxy,\\[-1mm]xxyxyxy, xyy\}\end{array}$\end{tabular}} \\
\hline
$6$ & \multicolumn{2}{|p{0.85\textwidth}|}{\begin{tabular}[t]{@{}p{0.415\textwidth}|p{0.415\textwidth}@{}}\raggedright $\begin{array}{@{}l@{}}\{x, xxxy, xxxyxy, xxy, xxyxy,\\[-1mm]xxyxyxy, xy, y\}\end{array}$ & \raggedright $\begin{array}{@{}l@{}}\{xxxxy, xxxyxyxy, xxxyxxxyxy,\\[-1mm]xxxyxxy, xxxyxyxxy,\\[-1mm]xxyxxyxy, xxyxyxxyxyxy,\\[-1mm]xxyxyxyxy,\\[-1mm]xyy\}\end{array}$\end{tabular}} \\
\hline
$9$ & \multicolumn{2}{|p{0.85\textwidth}|}{\begin{tabular}[t]{@{}p{0.415\textwidth}|p{0.415\textwidth}@{}}\raggedright $\begin{array}{@{}l@{}}\{x, xxxy, xxxyxy, xxy,\\[-1mm]xxyxy, xy, xyy, y\}\end{array}$ & \raggedright $\begin{array}{@{}l@{}}\{xxxxy, xxyy, xxxyxxxyxy,\\[-1mm]xxxyxxy, xxxyxyxxy,\\[-1mm]xxyxxyxy,\\[-1mm]xxyxyxy, xyxyy, xyyy\}\end{array}$\end{tabular}} \\
\hline
\multicolumn{2}{|p{0.52\textwidth}|}{\textbf{Formula 4:}\quad \begin{minipage}[t]{0.5\textwidth}\textbf{2-chain:}\\[1mm]$u=xxy$ (pairs 28, 29),\\[-1mm]or $u=xxyy$ (pair 27)\\[-1mm]$v=xyyyy\in W$\\[-1mm]$\omega=(xxy)yyy=(xxyy)yy=x(xyyyy)$\end{minipage}} & \begin{minipage}[t]{0.36\textwidth}\textbf{Incompatibility:}\\[1mm]$xyxyyy \in N,\ [xyxyyy]\in J$\end{minipage} \\
\hline
\centering\textbf{Pair} & \multicolumn{1}{|p{0.436\textwidth}|}{\centering\textbf{$N$}} & \multicolumn{1}{p{0.436\textwidth}|}{\centering\textbf{$W$}} \\
\hline
$27$ & \multicolumn{2}{|p{0.85\textwidth}|}{\begin{tabular}[t]{@{}p{0.415\textwidth}|p{0.415\textwidth}@{}}\raggedright $\begin{array}{@{}l@{}}\{x, xxy, xy, xyxyy, xyxyyy,\\[-1mm]xyy, xyyy, y\}\end{array}$ & \raggedright $\begin{array}{@{}l@{}}\{xxxy, xxyy, xxyxy,\\[-1mm]xyxyxyy, xyxyyxyxyyy,\\[-1mm]xyxyyxyy, xyxyyyxyy,\\[-1mm]xyyxyyy, xyyyy\}\end{array}$\end{tabular}} \\
\hline
$28$ & \multicolumn{2}{|p{0.85\textwidth}|}{\begin{tabular}[t]{@{}p{0.415\textwidth}|p{0.415\textwidth}@{}}\raggedright $\begin{array}{@{}l@{}}\{x, xy, xyxyxyy, xyxyy,\\[-1mm]xyxyyy, xyy, xyyy, y\}\end{array}$ & \raggedright $\begin{array}{@{}l@{}}\{xxy, xyxyxyxyy, xyxyxyyy,\\[-1mm]xyxyxyyxyxyy,\\[-1mm]xyxyyxyxyyy,\\[-1mm]xyxyyxyy, xyxyyyxyy,\\[-1mm]xyyxyyy, xyyyy\}\end{array}$\end{tabular}} \\
\hline
$29$ & \multicolumn{2}{|p{0.85\textwidth}|}{\begin{tabular}[t]{@{}p{0.415\textwidth}|p{0.415\textwidth}@{}}\raggedright $\begin{array}{@{}l@{}}\{x, xy, xyxyy, xyxyyy, xyy,\\[-1mm]xyyxyyy, xyyy, y\}\end{array}$ & \raggedright $\begin{array}{@{}l@{}}\{xxy, xyxyxyy,\\[-1mm]xyxyyxyxyyy, xyxyyxyy,\\[-1mm]xyxyyyxyy, xyyxyyxyyy,\\[-1mm]xyyxyyyxyyy, xyyyy\}\end{array}$\end{tabular}} \\
\hline
\multicolumn{2}{|p{0.52\textwidth}|}{\textbf{Formula 5:}\quad \begin{minipage}[t]{0.5\textwidth}\textbf{2-chain:}\\[1mm]$u=xxxy$\\[-1mm]$v=xyyy\in W$\\[-1mm]$\omega=(xxxy)yy=xx(xyyy)$\end{minipage}} & \begin{minipage}[t]{0.36\textwidth}\textbf{Incompatibility:}\\[1mm]$xxyyxy\in N, \ [xxyyxy]\in J$\end{minipage} \\
\hline
\centering\textbf{Pair} & \multicolumn{1}{|p{0.436\textwidth}|}{\centering\textbf{$N$}} & \multicolumn{1}{p{0.436\textwidth}|}{\centering\textbf{$W$}} \\
\hline
$13$ & \multicolumn{2}{|p{0.85\textwidth}|}{\begin{tabular}[t]{@{}p{0.415\textwidth}|p{0.415\textwidth}@{}}\raggedright $\begin{array}{@{}l@{}}\{x, xxy, xxyxy, xxyy,\\[-1mm]xxyyxy, xy, xyy, y\}\end{array}$ & \raggedright $\begin{array}{@{}l@{}}\{xxxy, xxyxxyxy, xxyxxyy,\\[-1mm]xxyxyxxyy,\\[-1mm]xxyxyxy, xxyyxxyyxy,\\[-1mm]xxyyxyy, xxyyxyxy,\\[-1mm]xyxyy, xyyy\}\end{array}$\end{tabular}} \\
\hline
$18$ & \multicolumn{2}{|p{0.85\textwidth}|}{\begin{tabular}[t]{@{}p{0.415\textwidth}|p{0.415\textwidth}@{}}\raggedright $\begin{array}{@{}l@{}}\{x, xxy, xxyy, xxyyxy,\\[-1mm]xy, xyxyy, xyy, y\}\end{array}$ & \raggedright $\begin{array}{@{}l@{}}\{xxxy, xxyxxyy,\\[-1mm]xxyxy, xxyyxxyyxy,\\[-1mm]xxyyxyy, xxyyxyxy,\\[-1mm]xyxyxyy,\\[-1mm]xyxyyxyy, xyyy\}\end{array}$\end{tabular}} \\
\hline
\end{longtable}
\endgroup

\section{Three generated AS--Regular algebras of global dimension 8 occurring as enveloping of standard monomial Lie Algebras}
\label{sec:threevarAS}

 There are $332$ Lyndon pairs $(N,W)$ arising in the classification for $|N|=8$ over the alphabet $X=\{x<y<z\}$. They are split into two tables,  see the table in this section and the table with all non-basis (No) cases in the next section.


In this section we collect here all $194$ pairs $(N,W)$ from the three-variable classification with $|N|=8$ for which $[W]$ forms a Gr\"obner--Shirshov basis of the Lie ideal generated by $[W]$, i.e.\ the basis (Yes) cases.  These are exactly the Lyndon pairs, such that for every $l \in N$ there is no 2-chain on $W$ which has the same multidegree as $l$. The original pair numbering and the sets $N$ and $W$ are retained from the source classification.

\begin{theorem}
For each of the standard Lyndon pairs $(N, W)$ given in the table below the corresponding universal enveloping algebra 
$U= U\mathfrak{g}$ is an s.f.p. three-generated Artin-Schelter regular algebra of global dimension $8$.
\end{theorem}

\begingroup
\footnotesize
\setlength{\tabcolsep}{4pt}
\renewcommand{\arraystretch}{1.12}
\begin{longtable}{|p{0.9cm}|p{0.43\textwidth}|p{0.43\textwidth}|}
\caption{Standard Lyndon pairs $(N,W)$ in three variables, $|N|=8$ (194 pairs).}\label{tab:threevar-yes}\\
\hline
\hline
\centering\textbf{Pair} & \multicolumn{1}{|p{0.415\textwidth}|}{\centering\textbf{$N$}} & \multicolumn{1}{p{0.415\textwidth}|}{\centering\textbf{$W$}} \\
\hline
\hline
$1$ & \multicolumn{2}{|p{0.85\textwidth}|}{\begin{tabular}[t]{@{}p{0.415\textwidth}|p{0.415\textwidth}@{}}\raggedright $\begin{array}{@{}l@{}}\{x, y, z, xy, xxy, xxxy, xxxxy, xxxxxy\}\end{array}$ & \raggedright $\begin{array}{@{}l@{}}\{xz, yz, xyy, xxyxy, xxxxxxy,\\[-1mm]xxxyxxy, xxxxyxxxy,\\[-1mm]xxxxxyxxxxy\}\end{array}$\end{tabular}} \\
\hline
$2$ & \multicolumn{2}{|p{0.85\textwidth}|}{\begin{tabular}[t]{@{}p{0.415\textwidth}|p{0.415\textwidth}@{}}\raggedright $\begin{array}{@{}l@{}}\{x, y, z, xy, xxy, xxxy, xxxxy, xxyxy\}\end{array}$ & \raggedright $\begin{array}{@{}l@{}}\{xz, yz, xyy, xxxxxy, xxxyxy,\\[-1mm]xxxyxxy, xxyxyxy,\\[-1mm]xxyxxyxy, xxxxyxxxy\}\end{array}$\end{tabular}} \\
\hline
$3$ & \multicolumn{2}{|p{0.85\textwidth}|}{\begin{tabular}[t]{@{}p{0.415\textwidth}|p{0.415\textwidth}@{}}\raggedright $\begin{array}{@{}l@{}}\{x, y, z, xy, xxy, xyy, xxxy, xxxxy\}\end{array}$ & \raggedright $\begin{array}{@{}l@{}}\{xz, yz, xxyy, xyyy, xxyxy,\\[-1mm]xyxyy, xxxxxy,\\[-1mm]xxxyxxy, xxxxyxxxy\}\end{array}$\end{tabular}} \\
\hline
$4$ & \multicolumn{2}{|p{0.85\textwidth}|}{\begin{tabular}[t]{@{}p{0.415\textwidth}|p{0.415\textwidth}@{}}\raggedright $\begin{array}{@{}l@{}}\{x, y, z, xy, xz, xxy, xxxy, xxxxy\}\end{array}$ & \raggedright $\begin{array}{@{}l@{}}\{yz, xxz, xyy, xzy,\\[-1mm]xzz, xyxz, xxyxy,\\[-1mm]xxxxxy, xxxyxxy,\\[-1mm]xxxxyxxxy\}\end{array}$\end{tabular}} \\
\hline
\end{longtable}
\endgroup
\section{The Lyndon pairs $(N, W)$ in three variables which are not standard}
In this section we study the Lyndon pairs $(N,W)$ in three variables, where $N$ is connected, has order 8 and $[W]$ is not a Gr\"{o}bner-Shirshov basis of the Lie ideal
$J= ([W])_{Lie}$.
\begin{proposition}
\label{prop:prop2}
In notation as above. Suppose $(N, W)$ is a Lyndon pair in the alphabet $X =\{x< y<z\}$, where $N$ is a connected set of order $|N|= 8$.
If $N$ contains a word $l$ of multidegree $\alpha$ such that a 2-chain $\omega$ on $W$ has the same multidegree
then the Lie ideal $J = ([W])_{Lie}$ contains the standard bracketing $[l]$ of $l$, and therefore $[W]$ is not a Gr\"{o}bner-Shirshov basis of the Lie ideal
$J= ([W])_{Lie}$.
\end{proposition}
\begin{proof}
Table~\ref{tab:threevar-no} contains all pairs $(N,W)$ which satisfy the hypothesis of the proposition.
We prove below a list of 23 formulas which exhaust all possible cases occurring in Table~\ref{tab:threevar-no}. 
In each case we list the concrete Lyndon pairs to which the formula applies. The pairs are characterized by the 
specific Lyndon word $l\in N$, and  the 2-chain $\omega$ with equal multidegrees. We compute the ambiguity 
$(u,v)_{\omega}$ and show how this computation implies $[l]\in J$. We only provide the detailed computation and omit the obvious explanations. 
\begin{enumerate}
\item[(0)]
\label{Formula0} 
Formula 0
		
	\noindent Pairs:
           191, 195, 198, 199,  200, 201,
              215, 216, 217, 219, 220, 221,
	          223, 224, 225, 247, 248, 249,
	          251, 252, 254, 255, 257, 258,
              259, 264, 265, 266, 267, 269, 270
	\[
	xzy \in N\quad
	u= xy, v= yz \in W\qquad \omega= (xy)z = x(yz).
	\]
	
	\[
	[[xy], z] = [[xz], y] + [x, yz]
	= [xzy] + [xyz].
	\]	
	\[
	(u, v)_{\omega} = [[xy], z] - [xyz]
	= [xzy] + [xyz] - [xyz]
	= [xzy].
	\]
	\item[(1)]
\label{Formula1}
Formula 1

\noindent Pair 11 
\[x y x y y \in N \quad  u= x x y y, v=x y y y \in W \quad \omega =(x x y y) y =x (x y y y)\]
We use (\ref{eq:formula1var1}) and  (\ref{eq:formula1var2}) to conclude that $[xyxyy]\in J.$
	
\item[(2)]
\label{Formula2}
Formula 2

\noindent Pair 24
\[x x y x y  \in N \quad u = x x x y, v=x x y y \in W \quad \omega = (x x x y) y = x (x x y y)\]

Here we use 
 (\ref{eq:formula2var1}) and  (\ref{eq:formula2var2}) to conclude that $[xxyxy]\in J.$

\item[(3)]
\label{Formula3}
Formula 3

\noindent Pair 6
\[x x x y x y  \in N \quad u= x x x x y, v= x y y \in W \quad \omega= (x x x x y) y= x x x (x y y)\]
In this case we use 
(\ref{eq:formula3var1}) and  (\ref{eq:formula3var2}) to obtain $[xxxyxy]\in J.$

\noindent Formula 3A

\noindent Pair 319
\[y y y z y z  \in N \quad u= y y y y z, v= y z z \in W \quad \omega= (y y y y z) z= y y y (y z z)\]
The substitution $x\mapsto y$, $y\mapsto z$ in (\ref{eq:formula3var1}) and (\ref{eq:formula3var2}) gives $(u,v)_{\omega}=-2[yyyzyz]$, hence $[yyyzyz]\in J$.

\item[(4)]
\label{Formula4}
Formula 4

\noindent
	Pair 285
\[xzxzzz \in N \quad u =xxz, v = xzzzz \in W \quad \omega =(xxz)zzz= x(xzzzz)\]
\[\begin{array}{ll}[[[[x x z], z], z], z] &= [[[[x, x z], z], z], z] 
		 = [[[x, [[x z], z]], z], z] \\
		& = [[[x z], [x z z]], z] + [[x, [x z z z]], z] 
		= [[x z], [x z z z]] + [[x z], [x z z z]] + [x, [[x z z z], z]] \\
		& = 2 [x z x z z z] + [x x z z z z]. 
\end{array}
\]
\[(u, v)_{\omega} = [[[[xx z], z], z], z] - [x x z z z z] 
		 = 2 [x z x z z z]
\]
	\item[(5)]
\label{Formula5} 	Formula 5

	\noindent
Pairs:	16, 25, 35, 47, 49, 50, 71,76
	\[x y x z \in N \qquad u= x x z, v= x z y \in W\qquad \omega= (x x z) y= x( x z y)\]
	\[\begin{array}{ll}
		[[x x z], y] &= [[x, x z], y] 
		= [x y, x z] + \underbrace{[x, [x z y]]}_{\in J}
		\equiv [x y x z] \pmod{J}.
	\end{array}\]
\[(u, v)_{\omega} = [[x x z], y] - [x x z y] 
		\equiv [x y x z] - \underbrace{[x, x z y]}_{\in J} 
		\equiv [x y x z] \pmod{J}.
\]

\item[(6)]
\label{Formula6} 	Formula 6
	
	\noindent
Pairs:	61, 167, 173, 174, 175, 177
\[x y z y \in N\quad u = x y y, v= y y z\in W, xz \in W (\text{or} \ xzy\in W) \quad \omega = (x y y) z = x (y y z)\]
	\[	\begin{array}{ll}
		[[xyy], z] &= [[xy, y], z] = [[xy, z], y] + [xy, yz] 
		= [[xz, y], y] + [[x, [y, z]], y] + [xy, yz] \\
		&= [xzyy] + [[xyz], y] + [[xyz], y] + [x, [y, yz]] 
		= [xzyy] + 2[xyzy] + [x yyz]\\
        &\equiv 2[xyzy] + [x yyz]    (mod J).
	\end{array}
\]	
\[(u, v)_{\omega} = [[xyy], z] - [xyyz] 
		 \equiv [xyzy]  (mod J).
\]
\item[(7)]
\label{Formula7} 	Formula 7

	\noindent
	Pairs: 85, 89, 90, 91, 112, 116, 117, 118, 119, 132, 133, 134, 135, 137, 138, 139, 140
	\[x y x z \in N \quad u= x x y, v= y z \in W\quad \omega = (x x y) z = x (x y z)\]
\[[[x x y], z] = [[x, x y], z] 
		= [x z, x y] + [x, [[x y], z]] 
		= -[x y, x z] + [x, [x y z]]\]
\[	(u, v)_{\omega} = [[x x y], z] - [x, [x y z]] 
		= -[x y x z] + [x x y z] - [x x y z] 
		= -[x y x z]\]
Formula 7A

\noindent
	Pairs:	
		92,  120,   141,  143,  144
		\[ x y x z \in N \quad u= x x y, v = x y z, x z y \in W \quad \omega= (x x y) z = x (x y z)\]
	\[\begin{array}{ll}
 [[x x y], z] &= [[x, [x y]], z] = [[x z],[x y]] + [x, [[x y], z]] \\
		& = - [[x y], [x z]] + \underbrace{[x, [[x z], y]]}_{\in J} + [x,[x,[y,z]]] \\
		& \equiv - [x y x z] + [x x y z] \pmod{J}.
\end{array}
\]
\[(u, v)_{\omega} = [[x x y], z] - [x x y z] 
		= - [x y x z] + [x x y z] - [x x y z] 
		 \equiv - [x y x z] \pmod{J}.
\]
	Formula 7B

\noindent
Pair 142
\[ x y x z \in N \quad u= x x z, v= x z y\in W \quad \omega = (x x z) y = x (x z y)\]
\[[[x x z], y] = [[x, [x z]], y] 
		= [[x y], [x z]] + [x, [[x z], y]] 
		= [x y x z] + [x x z y] \]
\[ (u, v)_{\omega} = [[x x z], y] - [x x z y] 
		= [x y x z] + [x x z y] - [x x z y] 
		 = [x y x z].\]
Formula 7C

\noindent
Pair 136
\[
x y x z \in N \quad u= x x y, v= x y z, x x z \in W \quad \omega = (x x y) z = x (x y z)
\]
\[
\begin{array}{ll}
[[x x y], z] &= [[x, [x y]], z] = [[x z], [x y]] + [x, [[x y], z]]\\
		&= - [[x y], [x z]] + [x,  [[x z], y]] + [x, [x, [y, z]]] \\
        &= - [[x y], [x z]] + [[x,  [x z]], y] + [[x z], [x y]]+[x, [x, [y, z]]] \\
        &= - 2 [[x y], [x z]] + \underbrace{[[x,  [x z]], y]}_{\in J} +\underbrace{[x, [x, [y, z]]]}_{\in J} \\
        &\equiv - 2 [[x y], [x z]] \pmod{J}.
        \end{array}
        \]
\[ (u, v)_{\omega} = [[x x y], z] - [x x y z] \equiv - 2 [[x y], [x z]] - [x x y z] \equiv - 2 [[x y], [x z]] = -2[xyxz] \pmod{J}.\]
Formula 7D

	\noindent
	Pair 121
\[ x x z y \in N \quad u= x x y, v= y z, x y x z \in W\quad \omega =(x x y) z = x (x y z) \]
\[\begin{array}{ll}
 [[x x y], z] &= [[x, x y], z] 
		= [[x z], [x y]] + [x, [[x y], z]] \\
		& = - \underbrace{[[x y], [x z]]}_{\in J} + [x, [[x z], y]] + \underbrace{[x, [x, [y, z]]]}_{\in J} 
		 \equiv [x y x z] \pmod{J}.
\end{array}
\]
\[ (u, v)_{\omega} = [[x x y], z] - [x x y z] 
		\equiv [xyxz] - \underbrace{[x, [x, [y, z]]]}_{\in J} \pmod{J} 
		 \equiv [xyxz] \pmod{J}\]
\item[(8)]
\label{Formula8} 	Formula 8

	\noindent
Pairs: 51, 122, 145, 146,  147
\[x z y y \in N \quad u= x y y, v=y z \in W\quad \omega = (xyy)z = xy(yz)\]
	\[
	\begin{array}{ll}
[x y y, z] &= [[x y, y], z]=[[x y, z], y] + [x y, y z] =
		[[[x, z], y], y] + [[x, y z], y] + [x y, y z] \\
		&= [x z y y] + \left( [[x, y z], y] + [x y, y z] \right).
	\end{array}
\]	
		
\[	\begin{array}{ll}
		(u, v)_{\omega} &= [x y y, z] - [x y y z] 
		[x z y y] + \underbrace{[[x, y z], y] + [x y, y z] - [x[y[y z]] \ ]}_{\in J} \\
		&\equiv [x z y y] \pmod{J}.
	\end{array}
\]
Formula 8A

\noindent
Pair 148
\[x z y y \in N \quad u= x y y, v= y y z, x y z \in W \quad \omega =(x y y) z = x (y y z)\]	
\[\begin{array}{ll}
		[[x y y], z] &= [[[x y], y], z] 
		= [[[x y], z], y] + [[x y], [y, z]] \\
		& = ([[[x z], y], y] + [[x, [y,z]],y])+ ( [[x, [y,z]],y]+ [x, [y, [y z]]])\\
		& = [[x z], y, y] + 2 \underbrace{[[x y z], y]}_{\in J} + \underbrace{[x, [y y z]]}_{\in J} \\
		& \equiv [x z y y] \pmod{J}.
\end{array}
\]
\[\begin{array}{ll} 
(u, v)_{\omega} &= [[x y y], z] - [x, [y y z]] \\
		& \equiv [x z y y] - \underbrace{[x, [y y z]]}_{\in J} \equiv [x z y y] \pmod{J}.
	\end{array}
\]	
\item[(9)]
\label{Formula9} 	Formula 9

	\noindent Pairs:
54, 96, 126, 156, 158, 159, 205, 213, 231, 236, 237, 281, 282, 283, 289, 290, 292, 293
	\[
	xzzy \in N, \quad u= xzy, v= yz \in W\quad \omega= (xzy)z= xz(yz)
	\]
\[[[xzy], z] = [[xz, y], z]
		= [[xz, z], y] + \underbrace{[[xz], [yz]]}_{\in J} 
		\equiv [xzz, y] \pmod{J}. \]
\[(u, v)_{\omega} = [xzy, z] - \underbrace{[xz, yz]}_{\in J}
		\equiv [xzz, y] = [xzzy] \pmod{J}.
\]
Formula 9A

\noindent
Pairs: 238, 284, 291, 294, 295, 296
\[ x z z y \in N \quad u= x y, v= y z z, x z y \in W, \quad \omega= (x y) z z = x (y z z) \]
\[\begin{array}{ll}
[[[x y], z], z] &= [[[x z], y], z] + [[x, [y z]], z] \\
		        &= [[[x z] z], y] + [[x z], [y z]]  + [[x z], [y z]] + [x, [[y z], z]] \\
		        &= [x z z y] + 2 [[x z], [y z]] + [x, [y z z]] \\
		        &\equiv [x z z y] - 2 [x z z y] + [x, y z z] \pmod{J} \\
		        &= -[x z z y] + [x y z z].
\end{array}
\]	
The fourth relation uses  
\[[[x z], [y z]] \equiv -[x z z y] \pmod{J} \]
which is proven below.
\[	\begin{array}{ll}
		[[x z], [y z]] &= [[[x z], y], z] + [y, [[x z], z]] \\
		&= \underbrace{[[x z y], z]}_{\in J} - [[x z z], y] = -[x z z y] \pmod{J}
	\end{array}\]
\[	\begin{array}{ll}
	(u, v)_{\omega} &= [[[x y], z], z] - [x y z z] \\
		            &\equiv_{J} -[x z z y] + [x y z z] - [x y z z] \\
		            &\equiv -[x z z y] \pmod{J}.
	\end{array}
\]
Formula 9B

\noindent  Pair  268
\[ x z z y \in N \quad u= x y, v= y z z, x z y z \in W, \quad \omega= (x y) z z = x (y z z)\]
\[\begin{array}{ll}
 [[[x y], z], z] &= [[[x z], y], z] + [[x, [y z]], z] \\
                 &= [[[x z], z], y] + [[x z], [y z]] +[[x z], [y z]] + [xyzz]  \\
                  & = [xzzy] + \underbrace{2 [xzyz]}_{\in J} + [xyzz] \\
                  & \equiv [xzzy]  + [xyzz].
                  \end{array}
                  \]
 \[ (u, v)_{\omega} = [[[x y], z], z] - [x, [y z z]]  \equiv [x z z y] \pmod{J}.\]

\item[(10)]
\label{Formula10} 	Formula 10

	\noindent
Pair 160
	\[
	xzzy \in N, \quad u= xyz, \ v = yzz, \ xzy  \in W\quad \omega = (xyz)z=x(yzz) 
	\]
\[	
	\begin{array}{ll}
		[[xyz], z] &= [[x, [yz]], z] = [[xz], [yz]]   + [x, [[yz], z]] \\
		&= [[xz], [yz]] + \underbrace{[x, [yzz]]}_{\in J}\\
        &\equiv - [[xzz], y]\pmod{J}.
\end{array}
\]
Again we used the relation
\[[[xz], [yz]] = \underbrace{[[[xz], y], z]}_{\in J} + [y, [[xz], z]] \equiv - [[xzz], y] \pmod{J}. \]
\[	\begin{array}{ll}	
(u, v)_{\omega} &= [[xyz], z] - [x, [yzz]] \\
		        &\equiv - [[xzz], y] - \underbrace{[x, [yzz]]}_{\in J} \\
		        &\equiv - [xzzy] \pmod{J}.
	\end{array}
\]
\item[(11)]
\label{Formula11} 	Formula 11

	\noindent
Pairs: 
 161, 239, 286, 298, 299
\[xzzzy \in N \quad u= xzzy, \; v=  yz \in W \quad \omega= (xzzy)z = xzz(yz)\]
\[	
	\begin{array}{ll}
		[[xzzy], z] &= [[[xzz], y], z]\\ 
		&= [[[xzz], z], y] + \underbrace{[[xzz], [y, z]]}_{\in J} \\
		&\equiv [xzzzy] \pmod J.
	\end{array}
\]	
\[
\begin{array}{ll}
		(u, v)_{\omega} &= [[xzzy], z] - [[xzz], [yz]] \\
		&\equiv [xzzzy] - \underbrace{[[xzz], [yz]]}_{\in J} \pmod J. \\
		&\equiv [xzzzy] \pmod J
	\end{array}
\]
	
\item[(12)]
\label{Formula12} 	Formula 12

	\noindent
Pair 77
\[x y y x z \in N \quad u= x y x z, v= x z y \in W \quad \omega = (x y x z) y = x y (x z y)\]
\[
\begin{array}{ll} 
[[x y x z], y] &= [[[x y], [x z]], y]  = [[[x y], y], [x z]] + \underbrace{[[x y], [[x z], y]]}_{\in J} \\
		        & \equiv [x y y x z] \pmod{J}.
\end{array}
\]
\[\begin{array}{ll} 
 (u, v)_{\omega} &= [[x y x z], y] - [x y x z y] \\
		          & \underset{J}{\equiv} [x y y x z] - \underbrace{[[x y], [x z y]]}_{\in J} \\
		          & \equiv [x y y x z] \pmod{J}.
\end{array}
\]
\item[(13)]
\label{Formula13} 	Formula 13

	\noindent
	Pairs: 204, 234
	\[xzxzz \in N \qquad u= xxzz, \; v = xzzz \in W\qquad \omega = (x x z z)z = x (x z z z)\]
	\[
		[[xxzz], z] = [[x, [xzz]], z] = [[x, z], [xzz]] + [x, [[xzz], z]] = [xzxzz] + [x, [xzzz]],
	\]
	\[
	\begin{array}{ll}
		(u, v)_{\omega} &= [[xxzz], z] - [x, [xzzz]] 
		= [xzxzz] + [x, [xzzz]] - [x, [xzzz]] \\
		&= [xzxzz].
	\end{array}
	\]
\item[(14)]
\label{Formula14} 	Formula 14

	\noindent
	Pair 194 
\[ xxx z x z \in N \qquad u = xxxx z, v = x z z \in W \qquad \omega = (x x x x z) z = x x x (x z z)\]
\[
	\begin{array}{ll}
	[[xxxx z], z] &= [x, [[xxx z], z]] = [[x z], [xxx z]] + [x, [[xxx z], z]] \\
		& = - [[xxx z], [x z]] + [x, [x, [[xx z], z]]] \\
		& = - [[xxx z],[x z]] + [x, [[x z], [xx z]]] + [x, [x, [[xxz], z]]] \\
		& = - [[xxx z], [x z]] + [[x z], [x, [xx z]]] + [xxxx z z] \\
		& = - [xxx z x z] - [[xxx z], [xz]] + [xxxx z z] \\
		& = - 2 [xxx z x z] + [xxxx z z].
\end{array}
\]
\[ \begin{array}{ll}
(u, v)_{\omega} &= [[xxxx z], z] - [xxxx z z] \\
		        & = - 2 [xxx z x z] + [xxxx z z] - [xxxx z z] \\
		        & = - 2 [xxx z x z].
	\end{array}
\]
\item[(15)]
\label{Formula15} 	Formula 15

	\noindent
	Pairs:	
	 210, 211, 214

Pairs 210 and 211 are characterized by
\[ xx z x z \in N, \qquad u=xxx z, v= x z z \in W \quad \omega=(x x x z) z  =  x x (x z z).\]
Pair 214 is characterized by
\[ xx z x z \in N, \qquad u=xxx z, v= x x z z \in W \quad \omega=(x x x z) z  =  x (x x z z).\]
In both cases $\omega = xxxzz$ and $[x x x z z] = [x, [x x z z]]$, so the computation below applies to all three pairs.
\[ \begin{array}{ll}
[[xxx z], z] &= [[x, [xx z]], z] = [[x z], [xx z]] + [x, [[xx z], z]] \\
		& = - [[xx z], x z] + [x x x z z] = - [xx z x z] + [xx x z z]. 
\end{array}
\]
\[(u, v)_{\omega} = [[xxx z], z] - [xxx z z] = - [xx z x z] + [xxx z z] - [xxx z z] 
		 = - [xx z x z].
\]
	\item[(16)]
\label{Formula16} 	Formula 16

	\noindent
	Pairs:	 227, 253, 272, 275, 276
		\[x z y z \in N \qquad u=x y, v= y z z\in W, x z z \in W, \,\text{or}\, xzzy \in W \qquad \omega =(x y)z z = x (y z z)\]
	\[
	\begin{array}{ll}
		[[[x y], z], z] &= [[[x z], y], z] + [[x, [y z]], z] \\
		                &= [[[x z] z], y] + [[x z], [y z]] + [[x z], [y z]] + [x,[[ y z],  z]] \\
		                &= [[x z z], y] + [x z y z] + [x , [y z z]].
	\end{array}
	\]
	
\[	
\begin{array}{ll}
		(u, v)_{\omega} &= [[[x y], z], z] - [x y z z] \\
		              &= \underbrace{[x z z, y]}_{\in J} + 2 \cdot [x z y z] \\
		              &\equiv 2 [x z y z] \pmod{J}.
	\end{array}
\]
Formula 16 A

\noindent
	Pair 153	
	\[x z y z \in N \qquad u= x y z, v= y z z \in W\qquad \omega =(x y z) z= x (y z z) \]
	\[	
\begin{array}{ll}
	[[x y z], z] &= [[x, [y z]], z] = [[x z], [y z]] + [x, [[y z], z]] \\
		& = [x z y z] + [x y z z].
\end{array}
\]
\[
\begin{array}{ll}
(u, v)_{\omega} = [[x y z], z] - [x y z z] \\
		& = [x z y z] + [x y z z] - [x y z z] \\
		& = [x z y z].
	\end{array}
		 \]
	\item[(17)]
\label{Formula17} 	Formula 17

	\noindent
	Pair 110
\[xxzxy \in N \qquad u= xxy, \; v = xyxz \in W\qquad \omega = (xxy)xz = x(xyxz)\]
\[		
[[xxy], [x,z]] = [[x, [xy]], [x z]] 
         = [[x, [xz]], [xy]]+ [x,[[xy], [xz]]]
		= [xxzxy] +  [xxyxz]. \]		
	\[
	(u, v)_{\omega} = [[xxy], [x,z]]- [xxyzx]
		= [xxzxy]
	\]
\item[(18)]
\label{Formula18} 	Formula 18 A

	\noindent
	Pair 322
\[yzyzz \in N \qquad u= yyzz, \; v = yzzz \in W\qquad \omega = (yyzz)z = y(yzzz)\]
\[	[[yyzz],z] = [y, [yzz],z]
         = [[yz], [yzz]]+ [y,[yzz,z]]
		= [yzyzz] +  [yyzzz] \]	
\[		(u, v)_{\omega} = [[yyzz],z]- [yyzzz] = [yzyzz].\]
		
Formula 18B

\noindent
Pair 325

\[yyzyz \in N \qquad u= yyyz, \; v = yyzz \in W\qquad \omega = (yyyz)z = y(yyzz)\]	
	A computation analogous to that of Formula 2: the substitution $x\mapsto y$, $y\mapsto z$ in (\ref{eq:formula2var1}) and (\ref{eq:formula2var2}) implies
	\[
		(u, v)_{\omega} = -[yyzyz], \quad\text{hence}\quad [yyzyz]\in J.\]
\item[(19)]
\label{Formula19} 	Formula 19

	\noindent
	Pair 67
\[
xyxyyy\in N\quad u=xxy,\quad v=xyyyy\in W\quad
\omega=(xxy)yyy=x(xyyyy)
\]

In this case we use (\ref{eq:formula4var1}) and  (\ref{eq:formula4var2}) to conclude that $[xyxyyy]\in J.$
\item[(20)]
\label{Formula20} 	Formula 20

		\noindent 
Pairs: 222, 250, 260, 261, 263, 256
\[xzyy \in N \qquad u=xy, v= yyz \in W \qquad \omega = (xy)yz =x(yyz)
\]
	\[
\begin{array}{ll}
		[[[xy], y], z] &= [[[xy], z], y] + [[xy], [yz]] \\
		&= [[xz, y], y] + [[x, [yz]], y] + [[xy], [yz]] \\
		&= [xzyy] + [[xy], [yz]] + [x, [[yz], y]] + [[xy], [yz]] \\
		&= [xzyy] + 2[[xy], [yz]] + [x, [[yz], y]] \\
		&= [xzyy] + 2\underbrace{[xy, yz]}_{\in J} -\underbrace{[x, [y, yz]]}_{\in J}\\
        &\equiv [xzyy] \pmod J. 
	\end{array}
\]
\[
\begin{array}{ll}
	(u, v)_{\omega}	 &= [[[xy], y], z] - [xyyz]\\
		              &\equiv [xzyy] - [x, [yyz]]\\
                      &\equiv [xzyy] \pmod J.
                      \end{array}\]
\item[(21)]
\label{Formula21} 	Formula 21

	\noindent
	Pair 330
	\[yzyzzz \in N \qquad u= yyz, \; v = yzzzz \in W\qquad \omega = (yyz)zzz = y(yzzzz)\]
	We leave the reader to find
\[
		[[[[yyz]z],z],z] = 2[yzyzzz] + [yyzzzz]
\]
	\[
		(u, v)_{\omega} = 2[yzyzzz]
		\]

\item[(22)]
\label{Formula22} 	Formula 22

	\noindent
	Pair 300
\[x z z z y \in N \qquad u= x z y, v= y z z, x z z y \in W\qquad \omega= (x z y) z z = x z (y z z)\]
	\[		
	\begin{array}{ll}
		 [[[x z y], z], z] &= [[[[x, z], y], z], z] \\
		                    & = [[[[x, z], z], y], z] + [[[x, z], [y z]], z] \\
		                    & = \underbrace{[[x z z y], z]}_{\in J} + [[[x, z], z], [y, z]] + \underbrace{[[x, z], [[y, z], z]]}_{\in J}\\
		& \equiv [[x z z], [y, z]] \pmod{J} \\
		& = \underbrace{[[[x z z], y], z]}_{\in J} + [y, [[x z z], z]]\\
		& \equiv - [[x z z z ], y] \pmod J.
\end{array}
\]
\[\begin{array}{ll}	(u, v)_{\omega} &= [[[x z y], z], z] - [x z y z z] \\
		                            & \equiv - [x z z z y] - \underbrace{[[x, z], [y z z]]}_{\in J} \\
                                    &\equiv - [x z z z y] \pmod J.
                                    \end{array}
                                    \]	
\item[(23)]
\label{Formula23} 	Formula 23

	\noindent
	Pair 301
\[ 
x z z z z y \in N \qquad\qquad u = x z z z y, v= y z \in W \qquad (x z z z y) z = x z z z (y z)
\]
\[\begin{array}{ll}
 [[x z z z y], z] &= [[[x z z z], y], z] \\
		& = [[[x z z z], z], y] + \underbrace{[[x z z z], [y, z]]}_{\in J} \\
		& \equiv [x z z z z y] \pmod{J}.
\end{array}
\]
\[\begin{array}{ll}
		 (u, v)_{\omega} &= [[x z z z y], z] - [x z z z y z] \\
		& \equiv [x z z z z y] - \underbrace{[[x z z z], [y, z]]}_{\in J} \\
		& \equiv [x z z z z y] \pmod{J}.
\end{array}
	\]
\end{enumerate}
\end{proof}

\subsection{Non-basis (NO) cases: complete classification table}
\label{subsec:threevar-no-table}

We have derived an incompatibility $l \in N, [l]\in J$ in each of the formulas above and now we collect all $138$ non-basis (NO) pairs $(N,W)$ from the three-variable classification in a single table, grouped by the formula number that accounts for the incompatibility.

\begingroup
\footnotesize
\setlength{\tabcolsep}{4pt}
\renewcommand{\arraystretch}{1.12}
\begin{longtable}{|p{0.9cm}|p{0.43\textwidth}|p{0.36\textwidth}|}
\caption{Non-standard Lyndon pairs $(N,W)$ in three variables, $|N|=8$ (138 pairs).}\label{tab:threevar-no}\\
\hline
\hline
\multicolumn{2}{|p{0.52\textwidth}|}{\textbf{Formula 0:}\quad \begin{minipage}[t]{0.5\textwidth}\textbf{2-chain:}\\[1mm]$u=xy$\\[-1mm]$v=yz\in W$\\[-1mm]$\omega=(xy)z=x(yz)$\end{minipage}} & \begin{minipage}[t]{0.36\textwidth}\textbf{Incompatibility:}\\[1mm]$xzy\in N, \ [xzy]\in J$\end{minipage} \\
\hline
\centering\textbf{Pair} & \multicolumn{1}{|p{0.436\textwidth}|}{\centering\textbf{$N$}} & \multicolumn{1}{p{0.436\textwidth}|}{\centering\textbf{$W$}} \\
\hline
$191$ & \multicolumn{2}{|p{0.89\textwidth}|}{\begin{tabular}[t]{@{}p{0.436\textwidth}|p{0.436\textwidth}@{}}\raggedright $\begin{array}{@{}l@{}}\{x, y, z, xz, xxz, xzy, xxxz, xxxxz\}\end{array}$ & \raggedright $\begin{array}{@{}l@{}}\{xy, yz, xzz, xxzy, xzyy,\\[-1mm]xxzxz, xzxzy, xxxxxz,\\[-1mm]xxxzxxz, xxxxzxxxz\}\end{array}$\end{tabular}} \\
\hline
$195$ & \multicolumn{2}{|p{0.89\textwidth}|}{\begin{tabular}[t]{@{}p{0.436\textwidth}|p{0.436\textwidth}@{}}\raggedright $\begin{array}{@{}l@{}}\{x, y, z, xz, xxz, xzy, xxxz, xxzxz\}\end{array}$ & \raggedright $\begin{array}{@{}l@{}}\{xy, yz, xzz, xxzy,\\[-1mm]xzyy, xxxxz, xzxzy,\\[-1mm]xxxzxz, xxxzxxz, xxzxzxz,\\[-1mm]xxzxxzxz\}\end{array}$\end{tabular}} \\
\hline
$198$ & \multicolumn{2}{|p{0.89\textwidth}|}{\begin{tabular}[t]{@{}p{0.436\textwidth}|p{0.436\textwidth}@{}}\raggedright $\begin{array}{@{}l@{}}\{x, y, z, xz, xxz, xzy, xxxz, xxzy\}\end{array}$ & \raggedright $\begin{array}{@{}l@{}}\{xy, yz, xzz, xzyy, xxxxz,\\[-1mm]xxxzy, xxzxz, xzxzy, xxzyxz,\\[-1mm]xxxzxxz, xxzxxzy\}\end{array}$\end{tabular}} \\
\hline
\end{longtable}
\endgroup

\subsection*{Acknowledgements}

	V.N.I.-R.\ was supported by the Deutsche Forschungsgemeinschaft
	(DFG, German Research Foundation) -- project number 527263720 --
	during the main part of this research.

\end{document}